\documentclass[11pt]{amsart}
\usepackage{amsmath,amssymb,amsthm}
\usepackage{comment}
\usepackage{graphicx}
\usepackage[usenames]{color}
\usepackage[shortlabels]{enumitem}
\usepackage{hyperref}
\usepackage[left=30mm, right=30mm]{geometry}
\hypersetup{
setpagesize=false,
 bookmarksnumbered=true,
 bookmarksopen=true,
 colorlinks=true,
 linkcolor=green,
 citecolor=red,
}

\newtheorem{thm}{Theorem}[section]
\newtheorem{lem}[thm]{Lemma}
\newtheorem{cor}[thm]{Corollary}
\newtheorem{prop}[thm]{Proposition}

\newtheorem*{thmA}{Theorem A}
\newtheorem*{thmB}{Theorem B}
\newtheorem*{thmC}{Theorem C}
\newtheorem{observation}[thm]{Observation}
\newtheorem{notation}[thm]{Notation}

\newtheorem{rmk}[thm]{Remark}
\newtheorem{ex}[thm]{Example}

\newcommand{\CPb}{\overline{\mathbb{CP}}{}^{2}}
\newcommand{\CP}{{\mathbb{CP}}{}^{2}}

\newcommand{\SMod}{\mathrm{SMod}}

\DeclareMathOperator{\Mod}{\mathrm{Mod}}
\DeclareMathOperator{\Diff}{\mathrm{Diff}}

\begin{document}
\title[Genus-rising operations for Lefschetz fibrations]
{Genus-rising operations for achiral or nonorientable Lefschetz fibrations}

\author[N. Monden]{Naoyuki Monden}
\address{Department of Mathematics, Faculty of Science, \\Okayama University, 
Okayama 700-8530, Japan}
\email{n-monden@okayama-u.ac.jp}

\author[T. Yoshikawa]{Tomoya Yoshikawa}
\address{Department of Mathematics, Faculty of Science, \\Okayama University, 
Okayama 700-8530, Japan}
\email{p4bd8ad0@s.okayama-u.ac.jp}



\begin{abstract}
We construct genus-rising operations for achiral or nonorientable Lefschetz fibrations over $\mathbb{S}^2$ admitting sections of self-intersection $0$. 
Our operations provide explicit control of monodromy factorizations, enabling the construction of nonisomorphic Lefschetz fibrations on fixed $4$-manifolds. 
As applications, we obtain infinitely many achiral (resp. nonorientable) Lefschetz fibrations of mutually distinct fiber genera on a fixed $4$-manifold and arbitrarily many pairwise nonisomorphic achiral (resp. nonorientable) Lefschetz fibrations of the same fiber genus on the same manifold. 
As a further application, combining our construction with recent work of Camponovo and Zuddas \cite{CZ}, we show that every closed orientable $4$-manifold admits infinitely many pairwise nonisomorphic achiral Lefschetz fibrations of every sufficiently large genus after at most two stabilizations. 
\end{abstract}
\maketitle

\section{Introduction}\label{Intro}
Achiral Lefschetz fibrations over $\mathbb{S}^2$ allow both positive and negative critical points, while nonorientable Lefschetz fibrations over $\mathbb{S}^2$ are defined on nonorientable total spaces. 
In both cases, the regular fibers are assumed to be closed connected surfaces. 
Precise definitions are recalled in Section~\ref{preliminaries}. 
Throughout this paper, all manifolds are assumed to be smooth and connected.

The work of Gompf--Stipsicz \cite{GS} and Donaldson \cite{Do} revealed a close relationship between chiral Lefschetz fibrations and symplectic structures on closed oriented $4$-manifolds. 
Since then, chiral Lefschetz fibrations have been studied extensively.
Indeed, many examples and obstructions are known. 

In contrast, comparatively little seems to be known about achiral Lefschetz fibrations. 
Although Etnyre and Fuller \cite{EF} showed that any $4$-manifold admitting one with a section also admits a near-symplectic structure, much less is known about their (non)existence and classification. 

Concerning nonexistence, to the best of our knowledge, the only known obstruction is the inequality $1-b_1+b_2\ge q\ge0$, for achiral Lefschetz fibrations on $4$-manifolds with positive definite intersection form, where $q$ denotes the number of negative vanishing cycles (see \cite{GS}).
As an immediate consequence, the connected sum $\sharp n(S^1\times S^3)$
does not admit an achiral Lefschetz fibration whenever $n>1$. 
Concerning existence, fundamental results are due to Harer \cite{Harer}, Miller--Ozbagci \cite{MO}, Etnyre--Fuller \cite{EF} and Camponovo--Zuddas \cite{CZ}. 
The first two proved that every orientable (resp. nonorientable) $4$-dimensional handlebody with handles of index at most two admits an achiral (resp. nonorientable) Lefschetz fibration over $\mathbb{D}^2$ whose fibers have nonempty boundary. 
The latter two showed that, for any closed oriented $4$-manifold $X$, the connected sums $X \sharp (\mathbb{S}^2\times \mathbb{S}^2)$ and $X \sharp (\mathbb{S}^2 \mathbin{\widetilde{\times}} \mathbb{S}^2)$ admit an achiral Lefschetz fibration over $\mathbb{S}^2$ with sections, with Etnyre and Fuller proving this earlier for simply connected $X$.

The classification of achiral and nonorientable Lefschetz fibrations is particularly poorly understood.
A fundamental problem is to determine the extent to which the total space determines the fibration structure.
This leads naturally to the study of nonisomorphic Lefschetz fibrations on a fixed $4$-manifold. 
We study two types of nonisomorphic Lefschetz fibrations on a fixed $4$-manifold. 
The first type consists of fibrations of different fiber genera, whereas the second consists of nonisomorphic fibrations of the same fiber genus.

To study the first type, we introduce the notion of a genus-rising operation. 
A procedure is called a \emph{genus-rising operation} if it can be applied arbitrarily many times and each application increases the fiber genus while preserving the diffeomorphism type of the total space.
The constructions in \cite{Harer,EF,CZ} suggest genus-rising operations for achiral Lefschetz
fibrations. 
We construct such operations for achiral or nonorientable Lefschetz fibrations, explicitly describing the resulting monodromy factorizations in terms of those of the original fibrations. 
\begin{thmA}
For every genus-$g$ achiral (resp. nonorientable) Lefschetz fibration $f:X\to\mathbb{S}^2$ admitting a section of self-intersection $0$ and every positive integer $h$, there exists a genus-rising operation $R_h$ transforming $f$ into a genus-$(g+h)$ achiral (resp. genus-$(g+2h)$ nonorientable) Lefschetz fibration $f_{R_h}:X\to\mathbb{S}^2$ admitting a section of self-intersection $0$. 
Moreover, $R_h$ is realized as a section sum with a fixed genus-$h$ achiral Lefschetz fibration on $\mathbb{S}^2\times\mathbb{S}^2$. 
\end{thmA}

We emphasize that (1) $R_h$ admits a description in terms of Kirby diagrams, and (2) a monodromy factorization of $f_{R_h}$ is obtained from a lift of a monodromy factorization of $f$ by adding explicitly specified vanishing cycles (see Theorem~\ref{thm:3}). 
This explicit control of monodromy is crucial for the classification results proved later. 
Although the assumption on the section may appear restrictive, we show that for a manifold $X$ admitting a genus-$g$ achiral (or nonorientable) Lefschetz fibration with a section of nonzero self-intersection, the connected sum $X \sharp (\mathbb{S}^2 \times \mathbb{S}^2)$ admits one with a section of self-intersection $0$ (see Theorem~\ref{thm:100}). 
While the existence results of \cite{EF,CZ} do not directly provide monodromy factorizations in terms of those of given Lefschetz fibrations, Theorem~\ref{thm:100} explicitly determines the fiber genus and a lift of the monodromy factorization of the resulting fibration from a given lift of a monodromy factorization of the original fibration. 
Moreover, we find that the achiral Lefschetz fibrations in \cite{CZ} mentioned above can be chosen to admit sections of self-intersection $0$ (see Section~\ref{exrem}). 
Combining this with Theorem~A, it follows that $X \sharp (\mathbb{S}^2\times \mathbb{S}^2)$ and $X \sharp (\mathbb{S}^2 \mathbin{\widetilde{\times}} \mathbb{S}^2)$ admit infinitely many achiral Lefschetz fibrations of mutually distinct fiber genera for every closed oriented $4$-manifold $X$.

We now turn to the second type. 
Many examples of nonisomorphic chiral Lefschetz fibrations on a fixed manifold with the same fiber genus are known (see, for example,  \cite{Baykur1,Baykur2,BaykurHayano,BaykurHayanoMonden,LS,ParkYun1,ParkYun2,ParkYun3,Smith1}). 
In particular, Baykur \cite{Baykur1,Baykur2} showed that any symplectic $4$-manifold, after sufficiently many blow-ups, admits arbitrarily many pairwise nonisomorphic chiral Lefschetz fibrations with the same fiber genus. 
The total space depends on the fiber genus, since the number of blow-ups increases with it.

The genus-rising operations $R_i$ are essentially different for different values of $i$.
Hence, for every integer $h\ge2$, applying the operations $R_1^{h-i}R_i$ $(i=1,\ldots,h)$ to $f$ yields $h$ pairwise nonisomorphic 
genus-$(g+h)$ achiral or genus-$(g+2h)$ nonorientable Lefschetz fibrations on $X$ (see Corollary~\ref{cor:1}). 
Combining this with Theorem~\ref{thm:100}, we obtain the following.
\begin{thmB}
If a closed $4$-manifold $X$ admits an achiral (resp. nonorientable) Lefschetz fibration with a section, then
$X\sharp(\mathbb{S}^2\times\mathbb{S}^2)$ admits arbitrarily many pairwise nonisomorphic achiral (resp. nonorientable) Lefschetz fibrations with the same fiber genus. 
\end{thmB}
In contrast to \cite{Baykur1,Baykur2}, the total space remains fixed.
Moreover, our construction also applies to nonorientable Lefschetz fibrations, which are not covered by the results of \cite{EF,CZ}.

The first examples of infinitely many nonisomorphic Lefschetz fibrations with the same fiber genus were constructed by Lee--Serván \cite{LS}. They are genus-$2h$ chiral Lefschetz fibrations on the ruled surface $(\Sigma_{h}\times \mathbb{S}^2)\sharp 4\CPb$ $(h\geq 2)$. 
To the best of our knowledge, this remains the only known family. 
We show that this phenomenon is not confined to the above family. 
We further obtain the following.
\begin{thmC}
For a closed oriented $4$-manifold $X$ admitting an achiral Lefschetz fibration with a section, there exists an integer $G>0$ such that, for every $g\ge G$, the manifold $X\sharp 2(\mathbb{S}^2\times\mathbb{S}^2)$ admits infinitely many pairwise nonisomorphic genus-$g$ achiral Lefschetz fibrations.
\end{thmC} 
We also remark that if the initial achiral (resp.~nonorientable) Lefschetz fibration admits a section of self-intersection $0$, one stabilization by $\mathbb{S}^2\times\mathbb{S}^2$ can be omitted from the constructions in Theorems~B and~C. 
Our constructions also preserve relative minimality. 
For every $g\ge1$ and $h\ge2$, $\Sigma_g\times\mathbb{S}^2$ admits at least $h$ pairwise nonisomorphic genus-$(g+h)$ achiral Lefschetz fibrations without stabilization, and $(\Sigma_g\times\mathbb{S}^2)
\sharp(\mathbb{S}^2\times\mathbb{S}^2)$ admits infinitely many pairwise nonisomorphic genus-$(g+h)$ achiral Lefschetz fibrations. 
For $g=0$, the corresponding genera are $h$ and $h+1$, respectively (see Example~\ref{ex:1}). 
Furthermore, given a lift of a monodromy factorization of the original fibration, one can write down lifts of monodromy factorizations for all fibrations produced in Theorems~B and~C.

Combining the construction of \cite{CZ}, which yields achiral Lefschetz
fibrations with sections of self-intersection $0$ as explained in Section~\ref{exrem}, with Corollary~\ref{cor:1} and Theorems~A and~\ref{thm:4}, we obtain the following corollary. 
Theorem~A is used to ensure the positivity of the fiber genus, as required in Theorem~\ref{thm:4}. 
\begin{cor}\label{cor:CZ}
For any closed oriented $4$-manifold $X$, both $X\sharp(\mathbb{S}^2\times\mathbb{S}^2)$ and $X\sharp(\mathbb{S}^2\widetilde{\times}\mathbb{S}^2)$ admit arbitrarily many pairwise nonisomorphic achiral Lefschetz fibrations of the same fiber genus. 
Moreover, there exists an integer $G>0$ such that, for every $g\ge G$, both $X\sharp2(\mathbb{S}^2\times\mathbb{S}^2)$ and $X\sharp(\mathbb{S}^2\widetilde{\times}\mathbb{S}^2) \sharp(\mathbb{S}^2\times\mathbb{S}^2)$
admit infinitely many pairwise nonisomorphic genus-$g$ achiral Lefschetz fibrations. 
\end{cor}
It remains unclear whether the number of stabilizations in Theorem~C can be reduced.

The paper is organized as follows. 
Sections~\ref{preliminaries}--\ref{Kirbydiagram} review achiral and nonorientable Lefschetz fibrations, monodromy factorizations, and Kirby diagrams. 
In Sections~\ref{LemmasKirby}--\ref{Nonconjugacy}, we construct genus-rising operations, prove Theorems~A, B, and~C, and establish the nonconjugacy of the relevant monodromy subgroups. 
In the final section, we present examples and several remarks, including a brief discussion of Lefschetz fibrations without sections.

\section{Preliminaries}\label{preliminaries}
\subsection{Achiral or nonorientable Lefschetz fibrations} 
Let $B$ be either $\mathbb{S}^2$ or $\mathbb{D}^2$.
Let $X$ be a $4$-manifold, assumed to be closed when $B=\mathbb{S}^2$ and compact with boundary when $B=\mathbb{D}^2$.
Denote by $\Sigma_g$ (resp. $N_g$) the closed orientable (resp. nonorientable) surface of genus $g$, where $N_g$ is the connected sum of $g$ copies of $\mathbb{RP}^2$. 

A smooth map $f:X\to B$ is called a \emph{genus-$g$ achiral {\rm (resp.} nonorientable{\rm)} Lefschetz fibration} if (i) $f^{-1}(\partial\mathbb{D}^2)=\partial X$ whenever $B=\mathbb{D}^2$; (ii) a regular fiber $F_g$ is diffeomorphic to $\Sigma_g$ (resp. $N_g$); and (iii) for each critical point $p\in X$, there exist local coordinate charts centered at $p$ and $f(p)$ in which $f$ is locally given by either $f(z_1,z_2)=z_1z_2$ or $f(z_1,z_2)=z_1\bar z_2$. 
When only the local model $f(z_1,z_2)=z_1z_2$ is allowed and $X$ is oriented, one recovers the classical (\emph{chiral}) Lefschetz fibration. 
(Chiral and achiral Lefschetz fibrations are collectively called \emph{orientable} Lefschetz fibrations.) 
A fiber containing a critical point is called a \emph{singular fiber}. 
It is obtained from a nearby regular fiber by collapsing a simple closed curve, called the \emph{vanishing cycle}, to a point. 
In the nonorientable case, a vanishing cycle is necessarily \emph{two-sided}, i.e., it admits an annular neighborhood. 
Throughout this paper, we assume that $f$ is injective on its critical set. 
A Lefschetz fibration is called \emph{relatively minimal} if no vanishing cycle bounds a disk or, in the nonorientable case, a M\"obius band in a regular fiber. 
We do not assume relative minimality unless otherwise stated.

Let $f_1 : X_1 \to B$ and $f_2 : X_2 \to B$ be Lefschetz fibrations. 
They are said to be \emph{isomorphic} if there exist a diffeomorphism $H : X_1 \to X_2$ and an orientation-preserving diffeomorphism $h : B \to B$ such that $f_2 \circ H = h \circ f_1$. 
In the orientable case, $H$ is required to be orientation-preserving.

When $B=\mathbb{S}^2$, a map $\sigma:\mathbb{S}^2\to X$ is called a \emph{section} if $f\circ\sigma=\mathrm{id}_{\mathbb{S}^2}$. 
The self-intersection number $\sigma^2$ of $\sigma(\mathbb{S}^2)$ is defined to be the Euler number of the normal $\mathbb{D}^2$-bundle of $\sigma(\mathbb{S}^2)$. 
In the orientable case, this agrees with the usual self-intersection number. 
When $X$ is nonorientable, the sign of $\sigma^2$ depends on
the choice of an orientation of the normal bundle of
$\sigma(\mathbb{S}^2)$, so only $|\sigma^2|$ is well defined
(see Section~\ref{DFact} for our convention). 
Let $f_i:X_i \to \mathbb{S}^2$ $(i=1,2)$ be genus-$g_i$ Lefschetz fibrations, where each $f_i$ is either achiral or nonorientable, 
with regular fibers $F_{g_i}$ and sections $\sigma:\mathbb{S}^2 \to X_1$ and $\tau :\mathbb{S}^2 \to X_2$ satisfying $\sigma^2=-\tau^2$, where this equality is understood with compatible normal-bundle orientations in the nonorientable case. 
The \emph{section sum} of $f_1$ and $f_2$ along $\sigma$ and $\tau$ is the Lefschetz fibration $X_1\sharp_{\sigma,\tau}X_2 \to \mathbb{S}^2$ 
obtained by taking the normal connected sum of $X_1$ and $X_2$ along $\sigma(\mathbb{S}^2)$ and $\tau(\mathbb{S}^2)$; this fibration is independent of the choice of gluing map up to isomorphism. 
Its regular fiber is diffeomorphic to $F_{g_1}\sharp F_{g_2}$. 
Hence the section sum has genus $g_1+g_2$ when both fibers have the same orientability, and genus $2g_1+g_2$ (resp. $g_1+2g_2$) when $F_{g_2}$ (resp. $F_{g_1}$) is nonorientable.

Let $f_i : X_i \to \mathbb{S}^2$ $(i=1,2)$ be genus-$g$ Lefschetz fibrations of the same type, either both achiral or both nonorientable. 
Their \emph{fiber sum} with respect to a fiber-preserving diffeomorphism $\phi$ is the genus-$g$ Lefschetz fibration $f:X_1\sharp_F X_2\to\mathbb{S}^2$ obtained by removing tubular neighborhoods of regular fibers and gluing the resulting manifolds along their boundaries via $\phi\times r$, where $r:\mathbb{S}^1\to \mathbb{S}^1$ denotes the standard reflection. 
We suppress the dependence on $\phi$ in the notation.

\section{Monodromy factorizations of Lefschetz fibrations}\label{DFact}
In this section, we review the monodromy factorizations of achiral and nonorientable Lefschetz fibrations. 
For further details on monodromy factorizations and their applications to Lefschetz fibrations, see \cite{Matsumoto,GS}.

\begin{figure}[ht]
\centering
\includegraphics[scale=.13]{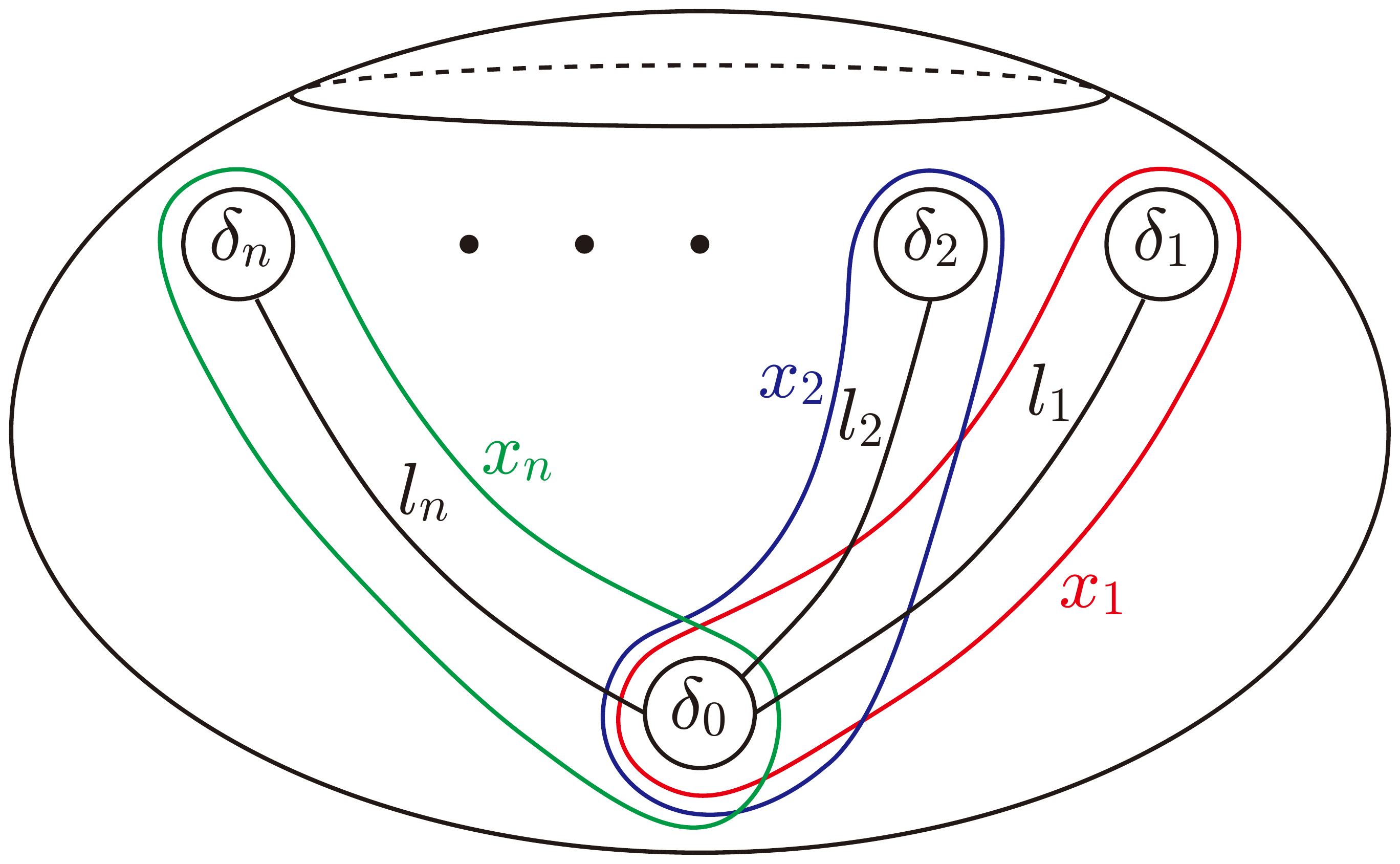}
\caption{The curves $x_1,x_2,\ldots,x_n$ and arcs $l_1,l_2,\ldots,l_n$ on $\Sigma_0^{n+1}$ with boundary components $\delta_0,\delta_1,\ldots,\delta_n$.} 
\label{fig0}
\end{figure}

Let $F_g^b$ be the compact surface obtained from $F_g$ by removing $b$ open disks. 
The mapping class group of $F_g^b$, denoted by $\Mod(F_g^b)$, is the group of isotopy classes of self-diffeomorphisms of $F_g^b$ fixing the boundary pointwise. 
In the orientable case, we restrict to orientation-preserving diffeomorphisms. 
Throughout this paper, we use the same notation for a diffeomorphism and its isotopy class, and for a simple closed curve and its isotopy class. 
For $\phi_1,\phi_2\in\Mod(F_g^b)$, the product $\phi_2\phi_1$ means that we first apply $\phi_1$ and then $\phi_2$. 
Let $t_c$ denote the Dehn twist about a simple closed curve $c$ on $F_g^b$. 
When $F_g^b$ is nonorientable, we always assume that $c$ is two-sided; the twist depends on a choice of orientation of a neighborhood of $c$, omitted from the notation.
We will repeatedly use the facts that $t_{\phi(c)}=\phi t_c\phi^{-1}$
in the orientable case and $t_{\phi(c)}=\phi t_c^{\pm1}\phi^{-1}$
in the nonorientable case (depending on the induced orientation of a neighborhood of $\phi(c)$), and that $t_ct_d=t_dt_c$ whenever $c$ and $d$ are disjoint. 
Let $\delta_0,\delta_1,\ldots,\delta_n$ be the boundary components of $\Sigma_0^{n+1}$. 
For $i=1,\ldots,n$, let $x_i$ be the simple closed curve obtained as the band sum of $\delta_0$ and $\delta_i$ along the arc $l_i$ (see Figure~\ref{fig0}).
Then the following relation, called the \emph{daisy relation}, holds (see \cite{PV,EMV,BKM}):
\[t_{\delta_n} \cdots t_{\delta_2} t_{\delta_1} t_{\delta_0}^{n-2} = t_{x_n} \cdots t_{x_2} t_{x_1}.\]
When $n=3$, the daisy relation reduces to the lantern relation, which was discovered by Dehn \cite{De} and rediscovered by Johnson \cite{Jo}. 

For a genus-$g$ achiral or nonorientable Lefschetz fibration $f:X\to B$ with vanishing cycles $v_1,\ldots,v_n$, the \emph{monodromy factorization} of $f$ is 
\[t_{v_n}^{\varepsilon_n}\cdots t_{v_2}^{\varepsilon_2} t_{v_1}^{\varepsilon_1}\]
in $\Mod(F_g)$, where $\varepsilon_i=1$ (respectively, $\varepsilon_i=-1$) corresponds to a positive (respectively, negative) Lefschetz singularity. 
If $B=\mathbb{D}^2$, then this product represents the boundary monodromy of $f$ in $\Mod(F_g)$.
If $B=\mathbb{S}^2$, then the total monodromy is trivial, and hence 
\[t_{v_n}^{\varepsilon_n}\cdots t_{v_2}^{\varepsilon_2} t_{v_1}^{\varepsilon_1} 
= \mathrm{id}\] in $\Mod(F_g)$. 
Conversely, every word $t_{v_n}^{\varepsilon_n}\cdots t_{v_2}^{\varepsilon_2} t_{v_1}^{\varepsilon_1}$ arises as the monodromy factorization of an achiral or nonorientable Lefschetz fibration over $\mathbb{D}^2$ with vanishing cycles $v_1,\ldots,v_n$. 
Moreover, if the corresponding word is equal to the identity in
$\Mod(F_g)$, then it arises as the monodromy factorization of an achiral or nonorientable Lefschetz fibration over $\mathbb{S}^2$.

The following theorem, due to Kas and Matsumoto \cite{Kas,Matsumoto} in the orientable case and to Yoshikawa \cite{Yoshikawa} in the nonorientable case, classifies achiral Lefschetz fibrations and nonorientable Lefschetz fibrations in terms of Hurwitz equivalence classes of monodromy factorizations. 
We omit the definition of Hurwitz equivalence. 
\begin{thm}[Kas--Matsumoto, Yoshikawa]\label{KMY}
Two relatively minimal genus-$g$ orientable (resp. nonorientable) Lefschetz fibrations with $g\geq 2$ (resp. $g\geq 3$) over $\mathbb{D}^2$ or $\mathbb{S}^2$ are isomorphic if and only if their monodromy factorizations are Hurwitz equivalent. 
\end{thm}

The monodromy representation of an achiral (resp.~nonorientable) Lefschetz fibration is defined as that of its restriction over the complement of the critical values. Its image, called the \emph{monodromy subgroup}, is generated by the Dehn twists along the vanishing cycles appearing in its monodromy factorization. Since the monodromy representations of isomorphic smooth surface bundles are conjugate after identifying the fundamental groups of their bases via the induced isomorphism and identifying their fibers with a fixed surface, so are their monodromy subgroups. Thus, we obtain the following lemma, which provides an isomorphism invariant. 
\begin{lem}\label{cor:2}
Let $f_1$ and $f_2$ be isomorphic genus-$g$ achiral (resp.~nonorientable) Lefschetz fibrations, where $g$ is arbitrary and
relative minimality is not assumed. 
Then their monodromy subgroups $G_1$ and $G_2$ are conjugate in $\Mod(F_g)$. 
\end{lem}

Since sections of achiral and nonorientable Lefschetz fibrations play an important role in our analysis of their total spaces in Section~\ref{Kirbydiagram}, we recall the relationship between the existence of sections and monodromy factorizations. 
Let $\delta_1,\delta_2,\ldots,\delta_b$ denote the boundary curves of $F_g^b$. 
Sections $\sigma_1,\ldots,\sigma_b$ of $f$ with self-intersection numbers $\sigma_i^2=-k_i$ for $i=1,\ldots,b$ exist if and only if the monodromy factorization of the identity in $\Mod(F_g)$ admits a lift to $\Mod(F_g^b)$ of the form
\[
t_{\tilde{v}_n}^{\varepsilon_n} \cdots t_{\tilde{v}_2}^{\varepsilon_2} t_{\tilde{v}_1}^{\varepsilon_1}
=
t_{\delta_b}^{k_b} \cdots t_{\delta_2}^{k_2} t_{\delta_1}^{k_1},
\]
where each $\tilde v_i$ is mapped to $v_i$ under the inclusion $F_g^b\hookrightarrow F_g$. 
When the total space is nonorientable, the sign of $k_i$ depends on the direction of the Dehn twist $t_{\delta_i}$, which corresponds to the choice of an orientation of the normal bundle of $\sigma_i(\mathbb{S}^2)$; the equality $\sigma_i^2=-k_i$ is understood with respect to this choice.

For two genus-$g_i$ achiral or nonorientable Lefschetz fibrations
$f_i:X_i \to \mathbb{S}^2$ $(i=1,2)$ with sections $\sigma$ and $\tau$,
let
\[t_{\tilde{v}_n}^{\varepsilon_n} \cdots t_{\tilde{v}_1}^{\varepsilon_1}
= t_{\delta}^k\] 
in $\Mod(F_{g_1}^1)$ and
\[t_{\tilde{w}_m}^{\eta_m} \cdots t_{\tilde{w}_1}^{\eta_1} = t_{\zeta}^{-k}\]
in $\Mod(F_{g_2}^1)$ be the corresponding lifts of their monodromy factorizations. 
Then the section sum $f: X_1\sharp_{\sigma,\tau} X_2 \to \mathbb{S}^2$
has the monodromy factorization
\[t_{\tilde{w}_m}^{\eta_m} \cdots t_{\tilde{w}_1}^{\eta_1}
\cdot t_{\tilde{v}_n}^{\varepsilon_n} \cdots t_{\tilde{v}_1}^{\varepsilon_1} = \mathrm{id}\]
in $\Mod(F_{g_1}\sharp F_{g_2})$, where $F_{g_1}\sharp F_{g_2}$ denotes the surface obtained from $F_{g_1}^1$ and $F_{g_2}^1$ by identifying $\delta$ with $\zeta$. 
Strictly speaking, different choices of the gluing map change the above monodromy factorization only by simultaneous conjugation.

Throughout this paper, all fiber sums are taken with respect to the identity gluing map $\phi=\mathrm{id}$. 
Hence, for two genus-$g$ achiral or nonorientable Lefschetz fibrations $f_i:X_i \to \mathbb{S}^2$ $(i=1,2)$ with monodromy factorizations $t_{v_n}^{\varepsilon_n} \cdots t_{v_1}^{\varepsilon_1} = \mathrm{id}$ and $t_{w_m}^{\eta_m} \cdots t_{w_1}^{\eta_1} = \mathrm{id}$ in $\Mod(F_g)$, and with lifts $t_{\tilde{v}_n}^{\varepsilon_n} \cdots t_{\tilde{v}_1}^{\varepsilon_1} = t_\delta^k$ and $t_{\tilde{w}_m}^{\eta_m} \cdots t_{\tilde{w}_1}^{\eta_1} = t_\delta^l$, the fiber sum $f:X_1\sharp_F X_2 \to \mathbb{S}^2$ has monodromy factorization \[t_{w_m}^{\eta_m} \cdots t_{w_1}^{\eta_1}\, t_{v_n}^{\varepsilon_n} \cdots t_{v_1}^{\varepsilon_1} = \mathrm{id},\] 
whose lift is \[t_{\tilde{w}_m}^{\eta_m} \cdots t_{\tilde{w}_1}^{\eta_1}\, t_{\tilde{v}_n}^{\varepsilon_n} \cdots t_{\tilde{v}_1}^{\varepsilon_1} = t_\delta^{k+l}.\]

\section{Kirby diagrams}\label{Kirbydiagram}
In this section, we review a construction of Kirby diagrams for the total spaces of genus-$g$ achiral or nonorientable Lefschetz fibrations. 
To construct a Kirby diagram of the total space $X$ of a genus-$g$ achiral or nonorientable Lefschetz fibration $f:X \to \mathbb{S}^2$, it suffices to choose a single section of $f$. 
Although this fact and the corresponding construction can be inferred from the examples in \cite{GS}, we are not aware of any reference giving a detailed general treatment. 
For completeness, we therefore include such a construction here. Throughout, we use a lift $t_{\tilde v_n}^{\varepsilon_n}\cdots t_{\tilde v_1}^{\varepsilon_1} = t_{\delta_b}^{k_b}\cdots t_{\delta_1}^{k_1}$ in $\Mod(F_g^b)$ as described in Section~\ref{DFact}.

For each $i=1,\ldots,b$, the image $\sigma_i(\mathbb{S}^2)$
intersects $F_g$ at a point $p_i$. 
Choose an open disk $D_i \subset F_g$ centered at $p_i$ so that $F_g^b= F_g \setminus (D_1 \cup \cdots \cup D_b)$. 
Fix a handle decomposition of $F_g$ consisting of one $0$-handle, $2g$ $1$-handles (resp. $g$ nonorientable $1$-handles), and one $2$-handle, chosen so that $D_1,D_2,\ldots,D_b$ are contained in the $0$-handle. 
By construction, the lifts $\tilde{v}_1,\tilde{v}_2,\ldots,\tilde{v}_n\subset F_g^b$ of the vanishing cycles $v_1,v_2,\ldots,v_n\subset F_g$ are disjoint from $D_1,D_2,\ldots,D_b$.

Decompose the base $\mathbb{S}^2$ of $f$ into two disks $\mathbb{D}_1$ and $\mathbb{D}_2$ so that $\mathbb{D}_1$ contains all critical values of $f$ and $\mathbb{D}_2$ contains none. 
This yields genus-$g$ Lefschetz fibrations $f_i:X_i \to \mathbb{D}^2$ $(i=1,2)$. 
Since $f_2$ has no singular fibers, it is a trivial bundle $f_2: \mathbb{D}^2 \times F_g \to \mathbb{D}^2$. 

We first construct a Kirby diagram for $X_1$. 
Start with the Kirby diagram for $\mathbb{D}^2 \times F_g$ arising from the chosen handle decomposition of $F_g$. 
It consists of one $0$-handle, $2g$ $1$-handles (resp. $g$ nonorientable $1$-handles), and one $0$-framed $2$-handle corresponding to the unique $2$-handle of $F_g$. 
By an isotopy, we may assume that the disks $D_1,D_2,\ldots,D_b$ lie inside the attaching circle of this $0$-framed $2$-handle. 
The disk $\sigma_i(\mathbb{S}^2)\cap(\mathbb{D}^2\times F_g) =\mathbb{D}^2\times\{p_i\}$ may be isotoped to a cocore disk of the $0$-framed $2$-handle in the Kirby diagram for $\mathbb{D}^2\times F_g$. 
The Kirby diagram for $X_1$ is obtained from that for $\mathbb{D}^2 \times F_g$ by attaching a $2$-handle along each lift $\tilde{v}_1,\ldots,\tilde{v}_n$ of the vanishing cycles $v_1,\ldots,v_n$. 
The attaching circles are drawn in parallel levels, with the index increasing toward the reader. 
Their framings are one less than the page framing for positive Dehn twists and one greater than the page framing for negative Dehn twists. 
Since the lifts $\tilde{v}_1,\ldots,\tilde{v}_n$ are contained in $F_g^b= F_g \setminus (D_1 \cup \cdots \cup D_b)$, the attaching circles of these $2$-handles can be drawn disjoint from $p_i \in D_i$ for all $i=1,2,\ldots,b$. 
Although the disks $D_1,D_2,\ldots,D_b$ play no role in the construction of the Kirby diagram of $X_1$, we keep track of them since they will be used
in the construction of a Kirby diagram of $X$.  

The Kirby diagram for $X$ is obtained from that for $X_1$ by attaching the handles arising from the upside-down handle decomposition of $X_2=\mathbb{D}^2\times F_g$; namely, one $2$-handle, $2g$ $3$-handles (resp. $g$ nonorientable $3$-handles), and one $4$-handle. 
In the upside-down handle decomposition of $X_2$, the disk $\sigma_i(\mathbb{S}^2)\cap X_2=\mathbb{D}^2\times\{p_i\}$ forms the core disk of the dual $2$-handle. 
Consequently, for any chosen $i\in\{1,\ldots,b\}$, the attaching circle of the dual $2$-handle corresponding to the section $\sigma_i$ may be drawn as an unknot passing through the point $p_i$ and a point outside the attaching circle of the original $0$-framed $2$-handle. 
Since the core disk $\mathbb{D}^2\times\{p_i\}$ of the dual $2$-handle forms part of the section $\sigma_i$, the framing of the dual $2$-handle is measured using the trivialization of the normal bundle of $\sigma_i$ along $\partial D_i$. 
This is precisely the trivialization used to define $k_i$. Hence the framing agrees with the
self-intersection number of $\sigma_i$. 
Since $\sigma_i^2=-k_i$, the framing of this dual $2$-handle is $-k_i$.
Attaching this dual $2$-handle together with the remaining $3$- and $4$-handles yields $X$. 
Since a Kirby diagram records only the $0$-, $1$-, and $2$-handles, a single dual $2$-handle corresponding to any chosen section already gives a Kirby diagram of $X$.

Although the unknot corresponding to a chosen section is generally linked with the attaching circles corresponding to the vanishing cycles, the following observation will be useful later. 
\begin{observation}\label{observ} 
By choosing the handle decomposition of $F_g$ suitably, we may arrange that the unknot corresponding to any prescribed section is unlinked from all attaching circles corresponding to the vanishing cycles.
\end{observation}
To see this, fix $i\in\{1,\ldots,b\}$. 
We may place the attaching circle of the unique $2$-handle of $F_g$ arbitrarily close to $D_i$. 
Since every lift $\tilde v_j$ is disjoint from $D_i$, no lift $\tilde v_j$ lies in the narrow region between $D_i$ and the attaching circle of this $2$-handle. 
The unknot corresponding to $\sigma_i$ may be chosen to pass through the point $p_i$ and a nearby point just outside the attaching circle of the $2$-handle. 
Consequently, the resulting unknot is geometrically unlinked from every attaching circle corresponding to a vanishing cycle.

\section{Lemmas concerning Kirby diagrams}\label{LemmasKirby}
We establish several lemmas needed for determining the diffeomorphism type of the total space of the fibrations in our results. 

\begin{lem}\label{lem:10}
Let $K_1$ and $K_2$ be attaching circles in a Kirby diagram such that $K_2$ is a $0$-framed meridian of $K_1$ (i.e., $K_2$ bounds a disk in $\mathbb{S}^3$ whose intersection with the link consists of a single transverse point with $K_1$). 
Then, for any attaching circle $K\neq K_2$ (possibly $K=K_1$), the over-under information at any crossing between $K_1$ and $K$ can be reversed by at most two handle slides of $K$ over $K_2$ and isotopies. 
The resulting Kirby diagram differs from the original one only in the over-under information at the specified crossing, with all framing coefficients unchanged. 
\end{lem}
\begin{proof}
Consider an attaching circle $K$ (possibly $K=K_1$) that passes under $K_1$ at a crossing. 
By sliding $K$ over $K_2$, we can reverse the over-under information at this crossing (see the left and right diagrams in Figure~\ref{fig1}).
If $K\neq K_1$, the framing of $K$ remains unchanged. 
If $K=K_1$, the framing of $K_1$ changes by $\pm 2$ (see the middle diagram in Figure~\ref{fig1}). 
In the latter case, sliding $K_1$ over $K_2$ as shown in the middle diagram of Figure~\ref{fig1} restores its original framing. 
In either case, the resulting Kirby diagram agrees with the original one outside the specified crossing, and the framing coefficient of each attaching circle agrees with its original value.

The case where $K$ passes over $K_1$ can be treated similarly, which completes the proof. 
\begin{figure}[ht]
\centering
\includegraphics[scale=.55]{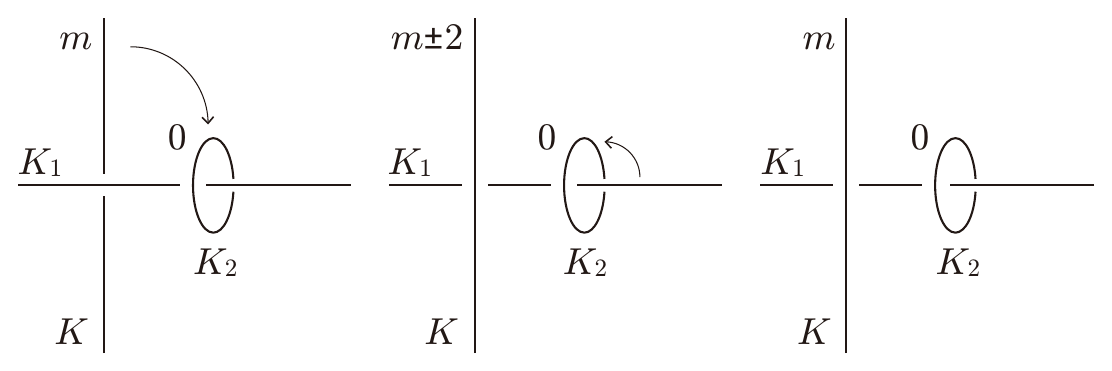}
\caption{Attaching circles $K_1,K_2$ and $K$.}
\label{fig1}
\end{figure}
\end{proof}

\begin{figure}[ht]
\centering
\includegraphics[scale=.30]{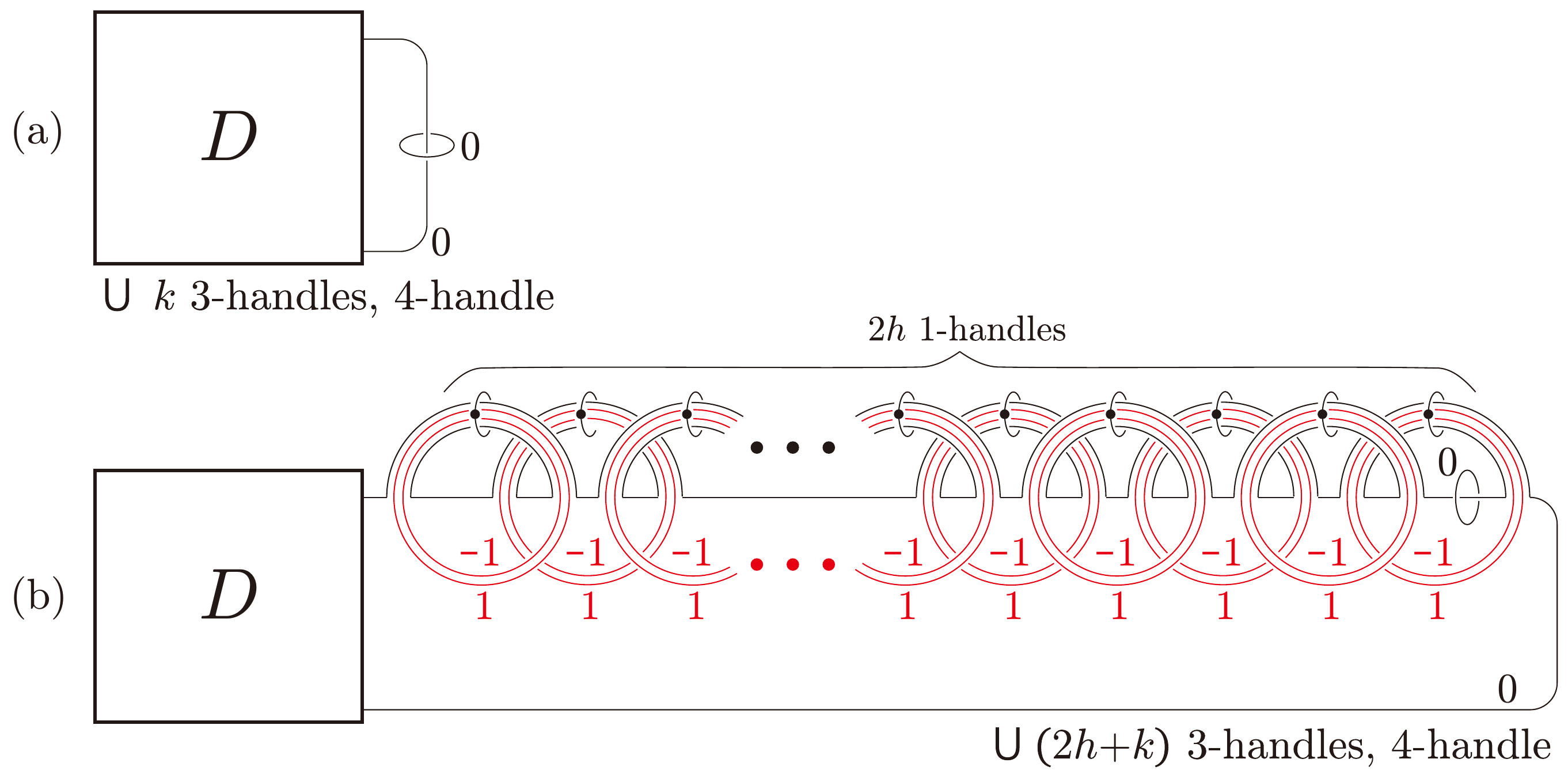}
\caption{Kirby diagrams: (a) for $X$ and (b) for $X_h$.}
\label{fig2}
\end{figure}

\begin{lem}\label{lem:11}
For an integer $h\geq 0$, let $X$ and $X_h$ be closed $4$-manifolds whose Kirby diagrams are shown in Figure~\ref{fig2} (a) and (b), respectively. 
Then $X$ is diffeomorphic to $X_h$ for every $h$. 
\end{lem}
\begin{proof}
Consider the Kirby diagram for $X_h$ as shown in Figure~\ref{fig2} (b). 
First, we slide the $2h$ $(-1)$-framed $2$-handles over the $2h$ $1$-framed $2$-handles, respectively, such that each pair passes through the same $1$-handle. 
This yields $2h$ $1$-framed unknots with their $0$-framed meridians (see the leftmost diagram in Figure~\ref{fig3}). 
\begin{figure}[ht]
\centering
\includegraphics[scale=.26]{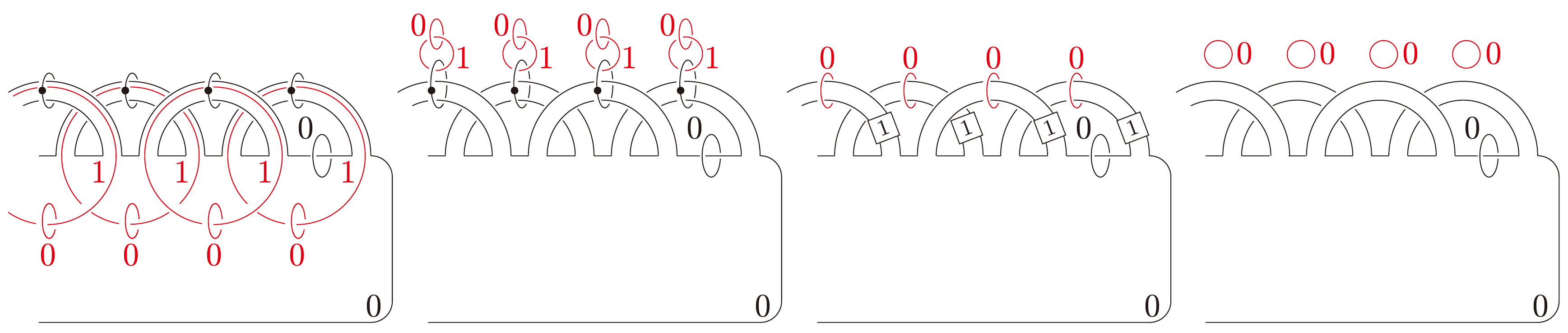}
\caption{}
\label{fig3}
\end{figure}
Then, by Lemma~\ref{lem:10}, we obtain the second diagram from the left in Figure~\ref{fig3}. 
Next, we remove the $2h$ canceling pairs of $1$-handles and $1$-framed $2$-handles (see the third diagram from the left in Figure~\ref{fig3}). 
Focusing on the original $0$-framed attaching circle with its $0$-framed meridian, we have the rightmost diagram in Figure~\ref{fig3} by Lemma~\ref{lem:10}. 
After removing $2h$ canceling pairs of $0$-framed $2$-handles (whose attaching circles are unknots) and $3$-handles, we obtain Figure~\ref{fig2}(a) up to isotopy. 
Therefore, $X$ is diffeomorphic to $X_h$. 

This finishes the proof. 
\end{proof}

\begin{figure}[ht]
\centering
\includegraphics[scale=.30]{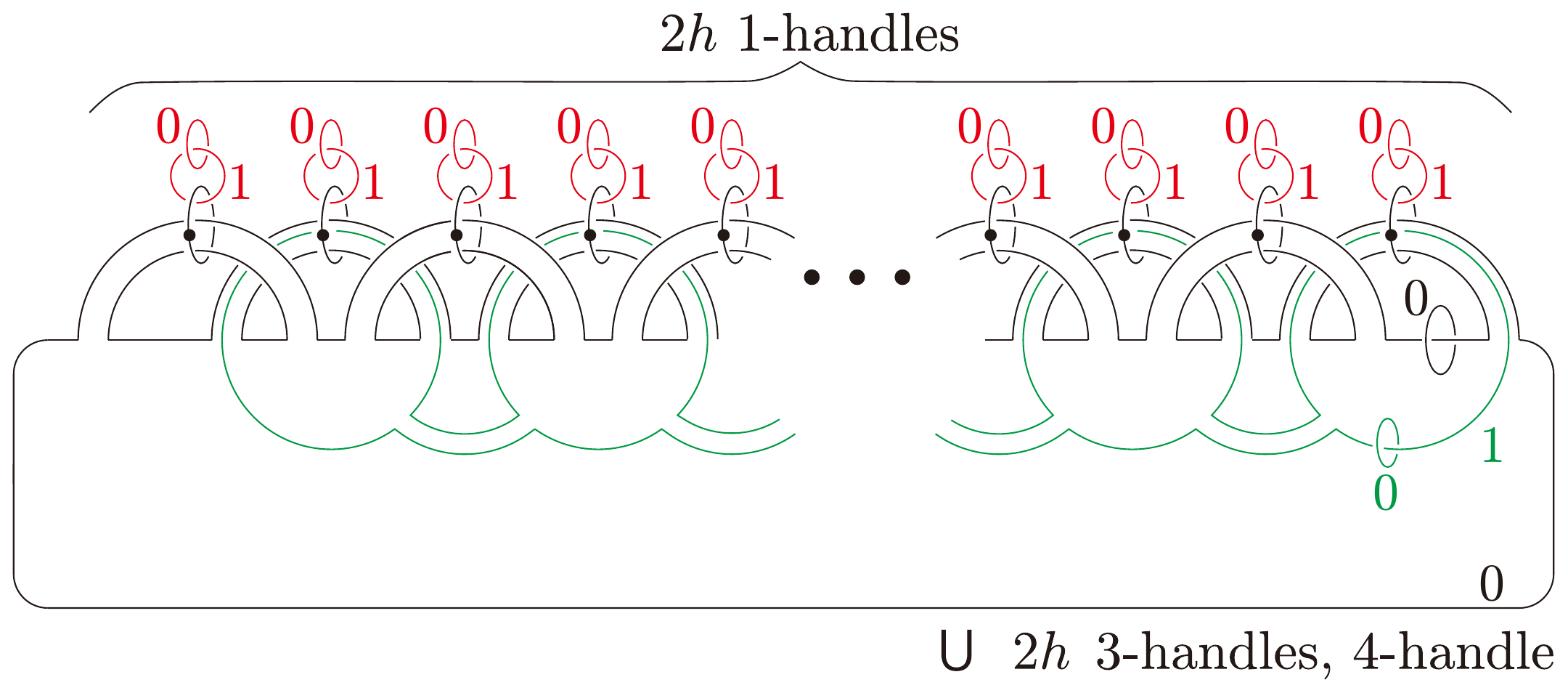}
\caption{The Kirby diagram for $W_h$ for an integer $h>0$.}
\label{fig4}
\end{figure}

\begin{lem}\label{lem:100}
For an integer $h\geq 1$, let $W_h$ be a closed $4$-manifold whose Kirby diagram is shown in Figure~\ref{fig4}. 
Then, $W_h$ is diffeomorphic to $(\mathbb{S}^2 \times \mathbb{S}^2) \sharp (\mathbb{S}^2 \times \mathbb{S}^2)$ when $h$ is odd, and to $(\mathbb{S}^2 \times \mathbb{S}^2) \sharp (\mathbb{S}^2 \mathbin{\widetilde{\times}} \mathbb{S}^2)$ when $h$ is even. 
\end{lem}
\begin{proof}
By removing the $2h$ canceling pairs of $1$-handles and $1$-framed $2$-handles, we have the diagram in Figure~\ref{fig5}. 
\begin{figure}[ht]
\centering
\includegraphics[scale=.30]{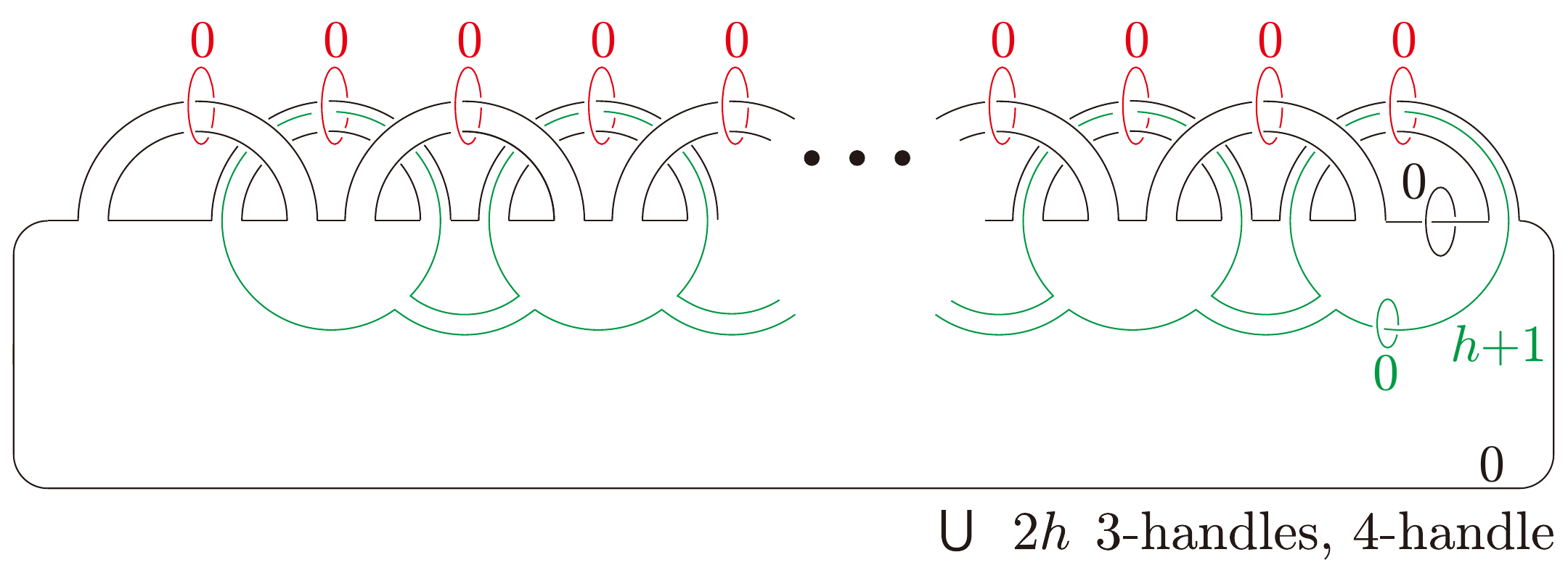}
\caption{The resulting Kirby diagram after removing $2h$ canceling pairs of $1$- and $2$-handles from Figure~\ref{fig4}.}
\label{fig5}
\end{figure}
Focusing on the $0$-framed attaching circle with its $0$-framed meridian, we obtain a Kirby diagram consisting of $2h$ $0$-framed unknots, a Hopf link with framings $0$ and $h+1$, and a Hopf link with framings $0$ and $0$ by Lemma~\ref{lem:10}. 
When we remove $2h$ canceling pairs of $0$-framed $2$-handles (whose attaching circles are unknots) and $3$-handles, we see that the manifold given by the resulting diagram is diffeomorphic to $(\mathbb{S}^2 \times \mathbb{S}^2) \sharp (\mathbb{S}^2 \times \mathbb{S}^2)$ if $h$ is odd, and to $(\mathbb{S}^2 \times \mathbb{S}^2) \sharp (\mathbb{S}^2 \mathbin{\widetilde{\times}} \mathbb{S}^2)$ if $h$ is even, which completes the proof. 
\end{proof}

Let the $1$-handles in Figure~\ref{fig2} (b) be denoted by $H_i^{(1)}$ from right to left for $i=1,2,\ldots,2h$, and let $H_i^{(2)}$ be the $2$-handle that forms a canceling pair with $H_i^{(1)}$ for each $i=1,2,\ldots,2h$. 

\begin{figure}[ht]
\centering
\includegraphics[scale=.30]{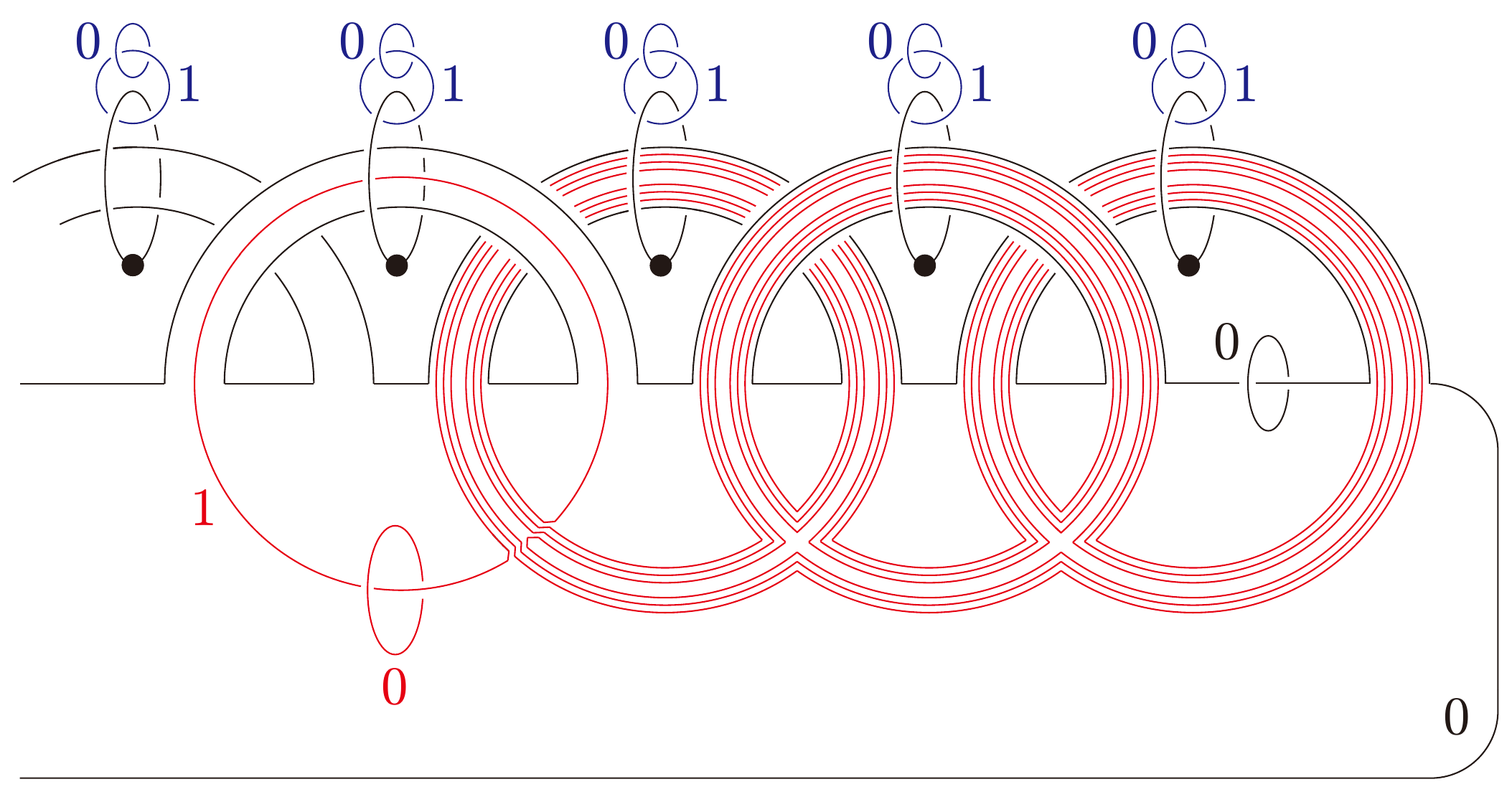}
\caption{The subdiagram obtained from the second diagram from the left in Figure~\ref{fig3} by attaching a $1$-framed $2$-handle $H_{e_3}$ along a curve $e_3$ with its $0$-framed meridian.}
\label{fig6}
\end{figure}

Based on the case where $m=3$ shown in Figure~\ref{fig6}, we consider a diagram $D_m$ for any integer $m$, which is obtained from the second diagram from the left in Figure~\ref{fig3} by attaching a $1$-framed $2$-handle $H_{e_m}$ along a curve $e_m$ with its $0$-framed meridian. 
The curve passes once through $H_4^{(1)}$, and passes through each of
$H_1^{(1)}$, $H_2^{(1)}$, and $H_3^{(1)}$ $m$ times from both the right and left sides. 
\begin{lem}\label{lem:12}
Let $X$ and $Z_m$ be closed orientable $4$-manifolds whose Kirby diagrams are shown in Figure~\ref{fig2} (a) and $D_m$ for any integer $m$, respectively. 
Then for any $m$, $Z_m$ is diffeomorphic to $X\sharp(\mathbb{S}^2\times \mathbb{S}^2)$. 
\end{lem}
\begin{proof}
We remove $H_{e_m}$ from the $1$-handles $H_1^{(1)},H_2^{(1)},H_3^{(1)},$ and $H_4^{(1)}$ by sliding it over $H_1^{(2)},$ $H_2^{(2)},H_3^{(2)},$ and $H_4^{(2)}$. 
Thus, by the definition of the attaching circle $e_m$, its framing can be changed to $2$. 
After removing all canceling pairs $(H_i^{(1)},H_i^{(2)})$ for $i=1,2,\ldots,2h$, using Lemma~\ref{lem:10}, we can bring the attaching circle $e_m$ with its $0$-framed meridian entirely in front of the rest of the diagram. 
Moreover, we can unknot $e_m$ by Lemma~\ref{lem:10}. 
Therefore, we obtain a Hopf link with framings $2$ and $0$, which represents $\mathbb{S}^2 \times \mathbb{S}^2$. 
The manifold corresponding to the resulting diagram is $X\sharp (\mathbb{S}^2\times \mathbb{S}^2)$, which completes the proof. 
\end{proof}

\section{Proofs of Theorems~A,~B and~C}\label{proofsofmain}
This section gives proofs of our main results.

\begin{figure}[ht]
\centering
\includegraphics[scale=.35]{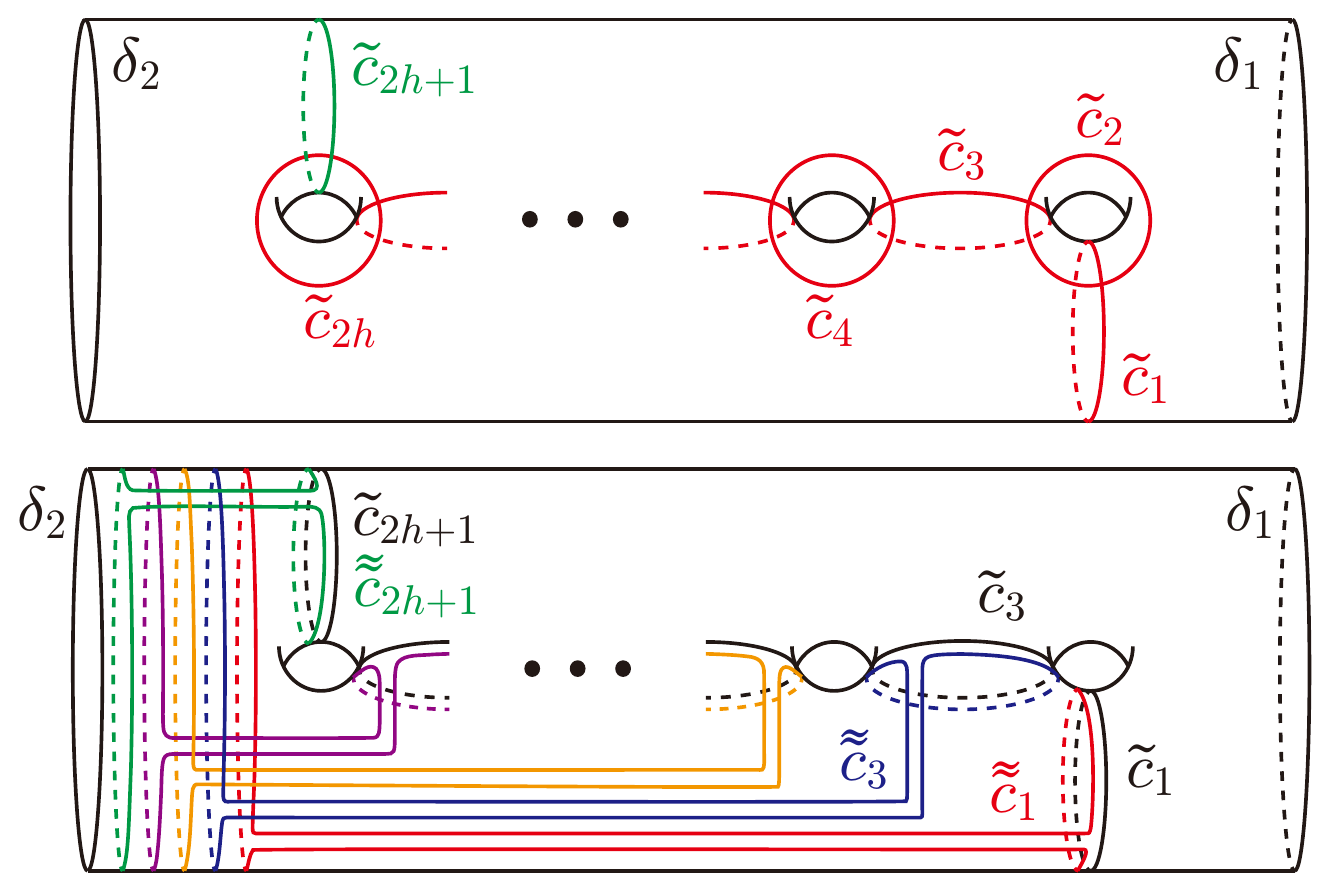}
\caption{The curves $\tilde{c}_1,\tilde{c}_2,\ldots,\tilde{c}_{2h+1}$ and $\tilde{\tilde{c}}_1,\tilde{\tilde{c}}_3,\ldots,\tilde{\tilde{c}}_{2h+1}$ on $\Sigma_h^2$ with boundary components $\delta_1$ and $\delta_2$.}
\label{fig7}
\end{figure}

For $h>0$, let $\tilde{c}_1,\tilde{c}_2,\ldots,\tilde{c}_{2h+1}$ be the simple closed curves on $\Sigma_h^2$ shown on the left-hand side of Figure~\ref{fig7}, and let
$c_1,c_2,\ldots,c_{2h+1}$ denote their images under the natural inclusion
$\Sigma_h^2 \hookrightarrow \Sigma_h$.
Then it is easy to see that the following relations hold in $\Mod(\Sigma_h^2)$:
\begin{align}
&t_{\tilde{c}_{2h}} t_{\tilde{c}_{2h}}^{-1} \cdots t_{\tilde{c}_2} t_{\tilde{c}_2}^{-1} t_{\tilde{c}_1} t_{\tilde{c}_1}^{-1}
= t_{\delta_2}^0 t_{\delta_1}^0, \quad \text{and} \label{trivial}\\
&t_{\tilde{c}_{2h}} t_{\tilde{c}_{2h}}^{-1} \cdots t_{\tilde{c}_4} t_{\tilde{c}_4}^{-1} t_{\tilde{c}_2} t_{\tilde{c}_2}^{-1} \cdot
 t_{\tilde{c}_{2h+1}} \cdots t_{\tilde{c}_3} t_{\tilde{c}_1} \cdot t_{\tilde{c}_1}^{-1} t_{\tilde{c}_3}^{-1} \cdots t_{\tilde{c}_{2h+1}}^{-1} 
= t_{\delta_2}^0 t_{\delta_1}^0. \label{trivial4}
\end{align}

Therefore, we obtain two genus-$h$ achiral Lefschetz fibrations, $\mathfrak{f}_h : Y_h \to \mathbb{S}^2$ with the lift \eqref{trivial} of its monodromy factorization and $\mathfrak{g}_h : W_h \to \mathbb{S}^2$ with the lift \eqref{trivial4} of its monodromy factorization, each admitting two disjoint sections of self-intersection $0$.

\begin{lem}
For each $h\geq 1$, the genus-$h$ achiral Lefschetz fibration $\mathfrak{g}_h : W_h \to \mathbb{S}^2$ admits two disjoint sections, $\tau_1$ and $\tau_2^+$ (resp. $\tau_2^-$), with self-intersection numbers $0$ and $h-1$ (resp. $-h+1$).  
\end{lem}
\begin{proof}
When $h=1$, this is immediate from \eqref{trivial4}.
From the relation \eqref{trivial4}, we have 
\begin{align*}
t_{\tilde{c}_{2h}} t_{\tilde{c}_{2h}}^{-1} \cdots t_{\tilde{c}_4} t_{\tilde{c}_4}^{-1} t_{\tilde{c}_2} t_{\tilde{c}_2}^{-1} \cdot 
t_{\tilde{c}_{2h+1}} \cdots t_{\tilde{c}_3} t_{\tilde{c}_1} \cdot t_{\tilde{c}_1}^{-1} t_{\tilde{c}_3}^{-1} \cdots t_{\tilde{c}_{2h+1}}^{-1} t_{\delta_2}^{-h+1} &= t_{\delta_2}^{-h+1} t_{\delta_1}^0, \\
t_{\tilde{c}_{2h}} t_{\tilde{c}_{2h}}^{-1} \cdots t_{\tilde{c}_4} t_{\tilde{c}_4}^{-1} t_{\tilde{c}_2} t_{\tilde{c}_2}^{-1} \cdot 
t_{\delta_2}^{h-1} t_{\tilde{c}_{2h+1}} \cdots t_{\tilde{c}_3} t_{\tilde{c}_1} \cdot t_{\tilde{c}_1}^{-1} t_{\tilde{c}_3}^{-1} \cdots t_{\tilde{c}_{2h+1}}^{-1} &= t_{\delta_2}^{h-1} t_{\delta_1}^0. 
 \end{align*}
By the daisy relation $t_{\delta_2}^{h-1} t_{\tilde{c}_{2h+1}} \cdots t_{\tilde{c}_3} t_{\tilde{c}_1} = t_{\tilde{\tilde{c}}_{2h+1}} \cdots t_{\tilde{\tilde{c}}_3} t_{\tilde{\tilde{c}}_1}$, where each curve $\tilde{\tilde{c}}_i$ is shown on the right-hand side of Figure~\ref{fig7}, we obtain the following relation:  
\begin{align}
t_{\tilde{c}_{2h}} t_{\tilde{c}_{2h}}^{-1} \cdots t_{\tilde{c}_4} t_{\tilde{c}_4}^{-1} t_{\tilde{c}_2} t_{\tilde{c}_2}^{-1} \cdot 
t_{\tilde{c}_{2h+1}} \cdots t_{\tilde{c}_3} t_{\tilde{c}_1} \cdot
t_{\tilde{\tilde{c}}_1}^{-1} t_{\tilde{\tilde{c}}_3}^{-1} \cdots t_{\tilde{\tilde{c}}_{2h+1}}^{-1} &= t_{\delta_2}^{-h+1} t_{\delta_1}^0. \label{trivial5} \\
t_{\tilde{c}_{2h}} t_{\tilde{c}_{2h}}^{-1} \cdots t_{\tilde{c}_4} t_{\tilde{c}_4}^{-1} t_{\tilde{c}_2} t_{\tilde{c}_2}^{-1} \cdot 
t_{\tilde{\tilde{c}}_{2h+1}} \cdots t_{\tilde{\tilde{c}}_3} t_{\tilde{\tilde{c}}_1} \cdot t_{\tilde{c}_1}^{-1} t_{\tilde{c}_3}^{-1} \cdots t_{\tilde{c}_{2h+1}}^{-1} &= t_{\delta_2}^{h-1} t_{\delta_1}^0. \label{trivial6}
\end{align}
Since the images of $\tilde{c}_i$ and $\tilde{\tilde{c}}_i$ coincide under the natural inclusion $\Sigma_h^2 \hookrightarrow \Sigma_h$, these two relations are lifts of the monodromy factorization of $\mathfrak g_h$, which finishes the proof. 
\end{proof}

\begin{lem} For each $h\ge 1$, the following hold: \begin{itemize} 
\item $Y_h$ is diffeomorphic to $\mathbb{S}^2 \times \mathbb{S}^2$; and 
\item $W_h$ is diffeomorphic to $(\mathbb{S}^2 \times \mathbb{S}^2)\sharp(\mathbb{S}^2 \times \mathbb{S}^2)$ when $h$ is odd, and to $(\mathbb{S}^2 \times \mathbb{S}^2) \sharp(\mathbb{S}^2 \mathbin{\widetilde{\times}} \mathbb{S}^2)$ when $h$ is even. 
\end{itemize} \end{lem}
\begin{proof}
Consider the images of \eqref{trivial} and \eqref{trivial4} under the map
$\Mod(\Sigma_h^2) \to \Mod(\Sigma_h^1)$ induced by the natural inclusion 
$\Sigma_h^2 \hookrightarrow \Sigma_h^1$ gluing a disk along $\delta_2$. 
These are lifts of the monodromy factorizations of $\mathfrak f_h$ and
$\mathfrak g_h$, respectively, which are factorizations of $t_{\delta_1}^0$. 
Choose a handle decomposition of $\Sigma_h$ containing the disk bounded by $\delta_1$, as shown in Figure~\ref{fig8}. 
\begin{figure}[ht]
\centering
\includegraphics[scale=.35]{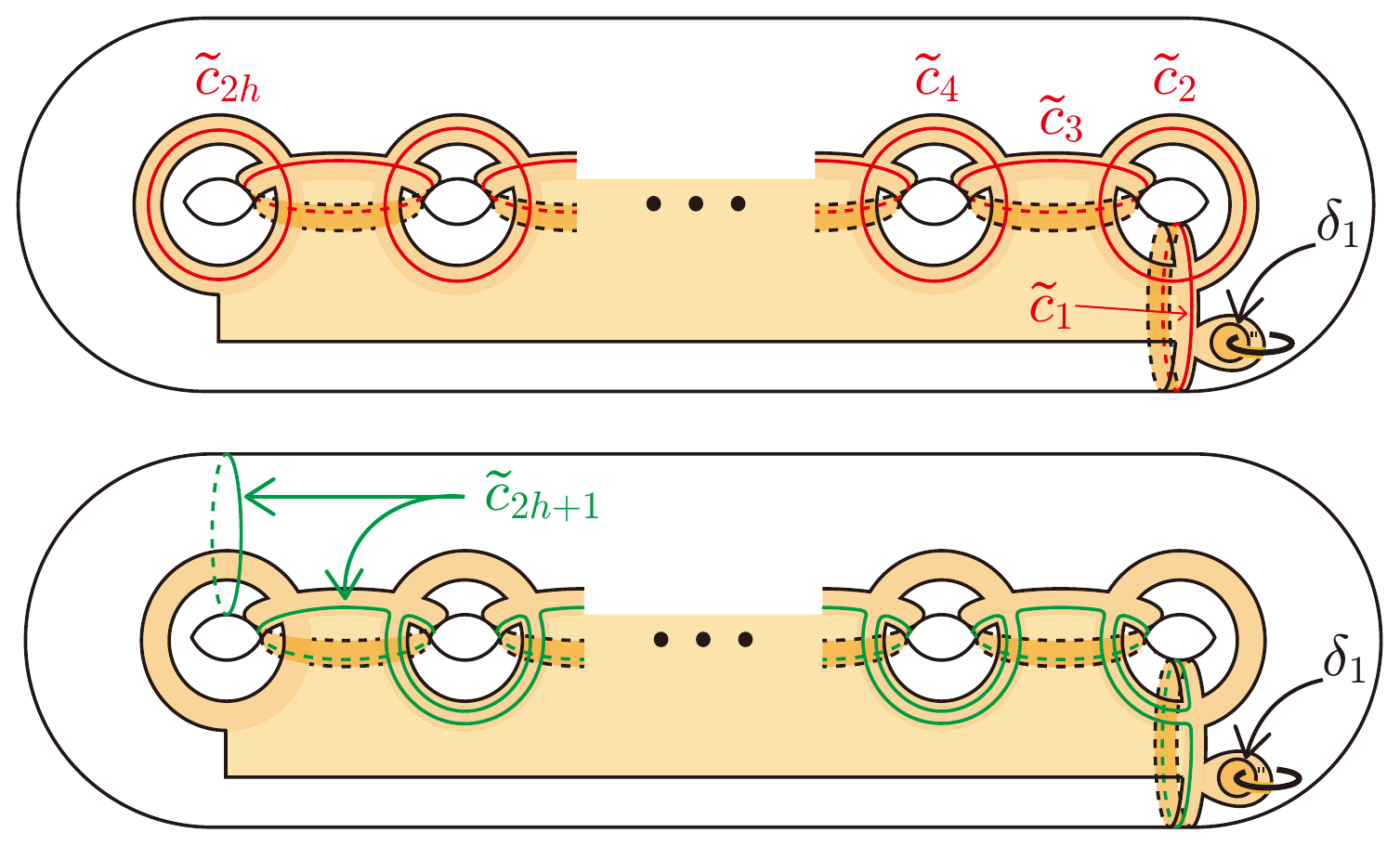}
\caption{A handle decomposition of $\Sigma_h$ containing the disk bounded by $\delta_1$. The small unknot passing through the center of the disk corresponds to the section. The curve $\tilde{c}_{2h+1}$ for the handle decomposition.}
\label{fig8}
\end{figure} 
When Lemma~\ref{lem:11} applies to the Kirby diagram of $Y_h$ obtained from the lift and the handle decomposition of $\Sigma_h$, the first claim follows immediately.  
Consider the Kirby diagram of $W_h$ obtained from the above lift and the handle decomposition of $\Sigma_h$. 
For each curve $c$ appearing in the lift of a monodromy factorization of $\mathfrak g_h$, slide the $(-1)$-framed $2$-handle for $t_c$ over the $1$-framed $2$-handle for $t_c^{-1}$. 
Note that the attaching circles of these handles lie on adjacent parallel levels. 
This yields the diagram in Figure~\ref{fig4}. 
(We see that the attaching circle corresponding to the vanishing cycle $\tilde{c}_{2h+1}$ in Figure~\ref{fig4} can be identified from Figure~\ref{fig8}.) 
Hence, the second claim follows immediately from Lemma~\ref{lem:100}. 
\end{proof}

\begin{notation}
Let
\[
\mathfrak{f}_{h}: \mathbb{S}^2 \times \mathbb{S}^2 \to \mathbb{S}^2
\]
be the genus-$h$ achiral Lefschetz fibration admitting two disjoint sections $\sigma_1$ and $\sigma_2$ of self-intersection $0$, whose lift of a monodromy factorization is given by \eqref{trivial} in $\Mod(\Sigma_h^2)$. 
Let \[ \mathfrak g_h : W_h \to \mathbb{S}^2 \] be the genus-$h$ achiral Lefschetz fibration, where \[ W_h= \begin{cases} (\mathbb{S}^2 \times \mathbb{S}^2)\sharp(\mathbb{S}^2 \times \mathbb{S}^2), & \text{if $h$ is odd},\\ (\mathbb{S}^2 \times \mathbb{S}^2) \sharp(\mathbb{S}^2 \mathbin{\widetilde{\times}} \mathbb{S}^2), & \text{if $h$ is even}. \end{cases} \] The fibration admits two disjoint sections $\tau_1$ and $\tau_2^+$ (resp. $\tau_2^-$) of self-intersection $0$ and $h-1$ (resp. $-h+1$), whose lift of a monodromy factorization is given by \eqref{trivial5} (resp. \eqref{trivial6}).
The curves defining the Dehn twists are shown in Figure~\ref{fig7}.
\end{notation}

Theorem~A immediately follows from the next theorem. 
\begin{thm}\label{thm:3}
Let $f:X \to \mathbb{S}^2$ be a genus-$g$ achiral (resp. genus-$g$ nonorientable) Lefschetz fibration with a section $\sigma$ of self-intersection $0$ and a lift $t_{\tilde{v}_n}^{\varepsilon_n}\cdots t_{\tilde{v}_1}^{\varepsilon_1} =t_\delta^0$ in $\Mod(\Sigma_g^1)$ (resp. $\Mod(N_g^1)$) of its monodromy factorization. 
For every positive integer $h$, there exists a genus-rising operation $R_h$ transforming $f$ into a genus-$(g+h)$ achiral (resp. genus-$(g+2h)$ nonorientable) Lefschetz fibration $f_{R_h}:X_{R_h} \to \mathbb{S}^2$ with a section of self-intersection $0$, satisfying the following properties: 
\begin{itemize}
\item $f_{R_h}$ is the section sum of $f$ and $\mathfrak{f}_{h}$;  
\item $X_{R_h}$ is diffeomorphic to $X$. On the level of handle decompositions, $R_h$ is realized by attaching $2h$ canceling $1/2$-handle pairs and $2h$ canceling $2/3$-handle pairs; and 
\item a lift of a monodromy factorization of $f_{R_h}$ is 
\begin{align}
t_{\tilde{v}_n}^{\varepsilon_n} \cdots t_{\tilde{v}_2}^{\varepsilon_2} t_{\tilde{v}_1}^{\varepsilon_1} 
 \cdot t_{\tilde{c}_{2h}} t_{\tilde{c}_{2h}}^{-1} \cdots t_{\tilde{c}_2} t_{\tilde{c}_2}^{-1} t_{\tilde{c}_1} t_{\tilde{c}_1}^{-1}
 = t_{\delta_1}^0  \label{trivial2}
\end{align}
in $\Mod(\Sigma_{g+h}^1)$ (resp. $\Mod(N_{g+2h}^1)$). 
\end{itemize}
\end{thm}
\begin{proof}
Recall that the relation \eqref{trivial} is a lift of the monodromy factorization of $\mathfrak{f}_{h}$, which is in $\Mod(\Sigma_{h}^2)$. 
Identifying the boundary component $\delta$ with $\delta_2$, and combining
\eqref{trivial} with $t_{\tilde{v}_n}^{\varepsilon_n}\cdots t_{\tilde{v}_1}^{\varepsilon_1} =t_\delta^0$ in $\Mod(\Sigma_g^1)$ (resp. $\Mod(N_g^1)$), we obtain the lift \eqref{trivial2} of the section sum $f_{R_h} : X_{R_h}=X\sharp_{\sigma,\sigma_2} (\mathbb{S}^2\times \mathbb{S}^2) \to \mathbb{S}^2$ of $f$ and $\mathfrak{f}_h$. 
Hence, we obtain a genus-$(g+h)$ achiral (resp. genus-$(g+2h)$ nonorientable) Lefschetz fibration $f_{R_h}:X_{R_h}\to \mathbb{S}^2$, with a section of self-intersection $0$ and the lift \eqref{trivial2}. 
Consider a handle decomposition of $\Sigma_{g+h}$ containing the disk bounded by $\delta_1$, as shown in the upper part of Figure~\ref{fig9}.  
\begin{figure}[ht]
\centering
\includegraphics[scale=.35]{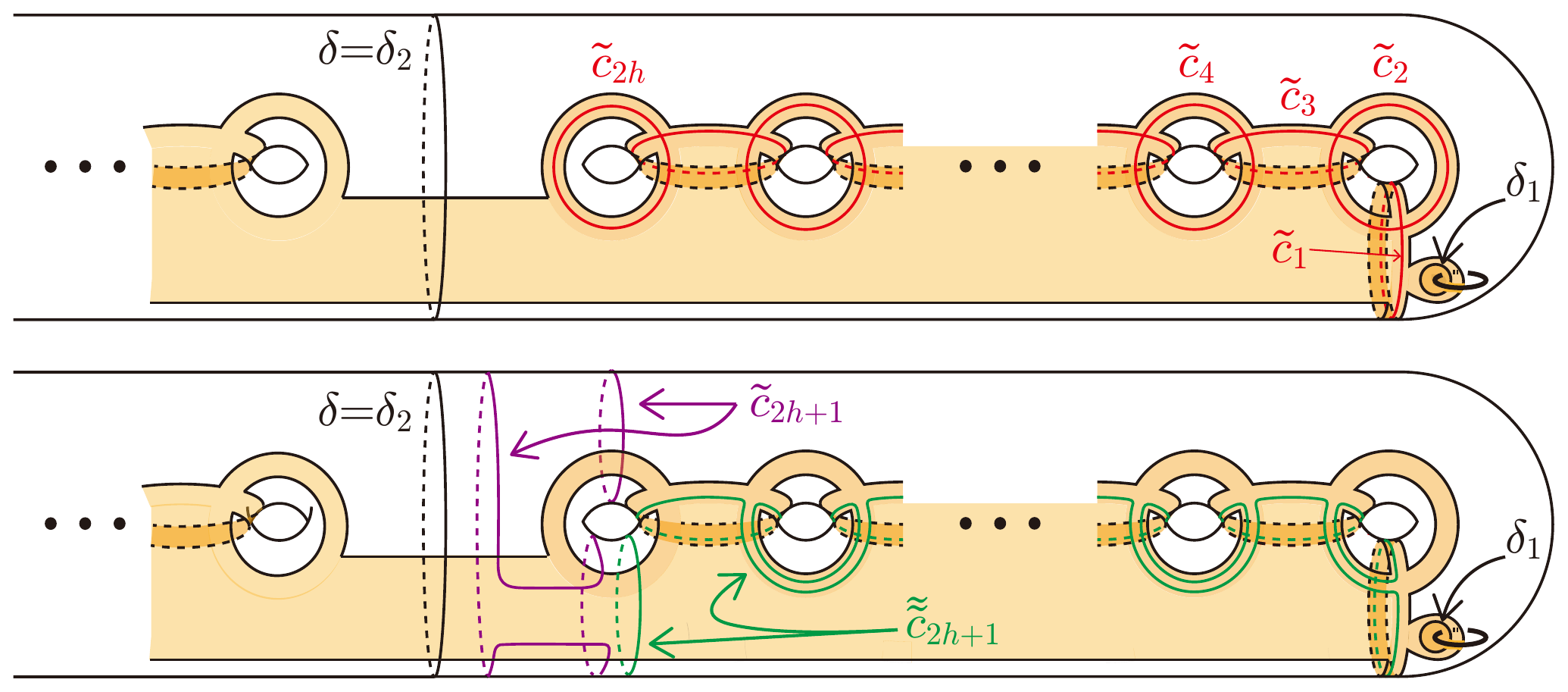}
\caption{A handle decomposition of $\Sigma_{g+h}$ containing the disk bounded by $\delta_1$. The small unknot passing through the center of the disk corresponds to the section. The curves $\tilde{c}_{2h+1}$ and $\tilde{\tilde{c}}_{2h+1}$ for the handle decomposition.}
\label{fig9}
\end{figure} 
Since both $f$ and $f_{R_h}$ admit sections of self-intersection $0$, Observation~\ref{observ}, the lift \eqref{trivial2}, and the handle decomposition of $\Sigma_{g+h}$ provide Kirby diagrams of $X$ and $X_{R_h}$, shown schematically in Figure~\ref{fig2} (a) and (b), respectively. 
By Lemma~\ref{lem:11}, the manifolds $X$ and $X_{R_h}$ are diffeomorphic. 
This completes the proof. 
\end{proof}

\begin{cor}\label{cor:1} 
With the notation of Theorem~\ref{thm:3}, let
$f_{R_{h_1}\cdots R_{h_n}}$ denote the Lefschetz fibration obtained from $f$ by successively applying
$R_{h_1},\ldots,R_{h_n}$.
For every integer $h\ge 2$, the genus-$(g+h)$ achiral (resp. genus-$(g+2h)$ nonorientable) Lefschetz fibrations $f_{R_1^{h-i}R_i}$ $(i=1,\ldots,h)$ are pairwise nonisomorphic. 
A monodromy factorization of each $f_{R_1^{h-i}R_i}$ can be obtained explicitly from a lift of a monodromy factorization of $f$. 
\end{cor}

\begin{proof}[Proof of Corollary~\ref{cor:1}]
We first show the achiral case.

Let $\tilde{c}_1^{(j)}$ and $\tilde{c}_2^{(j)}$ be the additional curves that are appended to a lift of the monodromy factorization of $f_{R_1^{j-1}}$ in order to obtain a lift of the monodromy factorization of $f_{R_1^j}$ for $j=1,\ldots,h-i$.
Similarly, let $c_1,\ldots,c_{2i}$ be the additional curves appended to a lift of the monodromy factorization of $f_{R_1^{h-i}}$ in order to obtain the monodromy factorization of $f_{R_1^{h-i}R_i}$. 
By Theorem~\ref{thm:3}, the monodromy factorization of $f_{R_1^{h-i}R_i}$ is given by
\[
t_{\tilde v_n}^{\varepsilon_n}\cdots t_{\tilde v_1}^{\varepsilon_1}
\cdot t_{\tilde c_2^{(1)}}t_{\tilde c_2^{(1)}}^{-1}
      t_{\tilde c_1^{(1)}}t_{\tilde c_1^{(1)}}^{-1} \cdots t_{\tilde c_2^{(h-i)}}t_{\tilde c_2^{(h-i)}}^{-1}
      t_{\tilde c_1^{(h-i)}}t_{\tilde c_1^{(h-i)}}^{-1}
\cdot t_{c_{2i}}t_{c_{2i}}^{-1}\cdots t_{c_1}t_{c_1}^{-1}
=\mathrm{id}.
\]

Let $U^{(j)} (\cong \Sigma_1^1)$ (resp.~$U_{2i} (\cong \Sigma_i^1)$)
denote a regular neighborhood of $\tilde c_1^{(j)} \cup \tilde c_2^{(j)}$ (resp.~$c_1 \cup \cdots \cup c_{2i}$), and let $I$, $\mathfrak G^{(j)}$, and $\mathfrak G_{2i}$ be the subgroups of $\Mod(\Sigma_{g+h})$ generated by $t_{\tilde v_1},\ldots,t_{\tilde v_n}$, $t_{\tilde c_1^{(j)}},t_{\tilde c_2^{(j)}}$, and $t_{c_1},\ldots,t_{c_{2i}}$, respectively. 
We denote by $G$ the monodromy subgroup of $f_{R_1^{h-i}R_i}$. 
Then $G=\langle I,\mathfrak G^{(1)},\ldots,\mathfrak G^{(h-i)},\mathfrak G_{2i} \rangle$. 
Regarding $\mathfrak G^{(j)}$ and $\mathfrak G_{2i}$ as subgroups of $\Mod(U^{(j)})$ and $\Mod(U_{2i})$, respectively, we have $\mathfrak G^{(j)} \cong B_3$ and $\mathfrak G_{2i} \cong B_{2i+1}$, where $B_n$ is the braid group of degree $n$ and the isomorphisms send the Dehn twist generators to the corresponding braid generators (see \cite[Section~9.4]{FM}).

Suppose first that $g\ge1$ and $i\le h-1$. 
Then the complement of $\Sigma_g^1\sqcup U^{(1)}\sqcup\cdots\sqcup U^{(h-i)}\sqcup U_{2i}$ is a sphere with $h-i+2\ge3$ boundary components. 
Hence the natural homomorphism from the product of the mapping class groups of these subsurfaces into $\Mod(\Sigma_{g+h})$ is injective
(see \cite[Corollary~3.8]{Stukow}). 
Therefore $G= I\times \mathfrak G^{(1)} \times\cdots\times \mathfrak G^{(h-i)} \times \mathfrak G_{2i}$. 
Then we have $(\mathfrak G^{(j)})^{ab} \cong \mathbb{Z}$ for any $j$ and $\mathfrak G_{2i}^{ab} \cong \mathbb{Z}$. 
Consequently, $G^{ab} \cong I^{ab}\oplus\mathbb Z^{h-i+1}$, and hence $\operatorname{rank}(G^{ab}) = \operatorname{rank}(I^{ab})+h-i+1$. 
Next suppose that $g\ge1$ and $i=h$. 
A surjection $I \times \mathfrak{G}_{2h} \to G$ gives  $\operatorname{rank}(I^{ab}) + \operatorname{rank}(\mathfrak{G}_{2h}^{ab}) \geq \operatorname{rank}(G^{ab})$. 
Since $\mathfrak{G}_{2h}^{ab}$ is a cyclic group generated by the class of $t_{c_1}$ by the braid relations $t_{c_j}t_{c_{j+1}}t_{c_j} = t_{c_{j+1}}t_{c_j}t_{c_{j+1}}$, we have $\operatorname{rank}(G^{ab}) \leq \operatorname{rank}(I^{ab}) + 1$.

Now suppose that $g=0$. 
Since $\Mod(\Sigma_0^1)$ is trivial, so is $I$.
If $i\le h-2$, then the same argument as above yields $\operatorname{rank}(G^{ab})=h-i+1$. 
If $i=h-1$, then $U^{(1)}\cap U_{2(h-1)}=\delta$ and $\Sigma_h=U^{(1)}\cup U_{2(h-1)}$. 
(Here, $\mathfrak G^{(1)}$ and $\mathfrak G_{2(h-1)}$ are regarded as subgroups of $\Mod(U^{(1)})$ and $\Mod(U_{2(h-1)})$, respectively.)
Hence, the kernel of the natural homomorphism $\Mod(U^{(1)})\times\Mod(U_{2(h-1)}) \to\Mod(\Sigma_h)$ is generated by $(t_\delta,t_\delta^{-1})$ (see \cite[Theorem~3.18]{FM}). 
This gives $G \cong (\mathfrak G^{(1)}\times\mathfrak G_{2(h-1)}) /\langle(t_\delta,t_\delta^{-1})\rangle$. 
By the chain relation $t_\delta = (t_{\tilde c_2^{(1)}}t_{\tilde c_1^{(1)}})^6 = (t_{c_{2(h-1)}}\cdots t_{c_1})^{4h-2}$ and the braid group descriptions of $\mathfrak G^{(1)}$ and $\mathfrak G_{2(h-1)}$
given above, $G^{ab}\cong \mathbb Z\oplus \mathbb Z/\gcd(12,4(h-1)(2h-1))\mathbb Z$, so $\operatorname{rank}(G^{ab})=1$. 
Finally, suppose that $i=h$. 
Note that $\delta$ bounds a disk in $\Sigma_h$, and so $t_\delta=1$ in $G$. 
The braid relations $t_{c_j}t_{c_{j+1}}t_{c_j} = t_{c_{j+1}}t_{c_j}t_{c_{j+1}}$ imply that $G^{ab}$ is cyclic generated by the class of $t_{c_1}$. 
Moreover, the chain relation $t_\delta=(t_{c_{2h}}\cdots t_{c_1})^{4h+2}$ gives $4h(2h+1)[t_{c_1}]=0$ in $G^{ab}$. 
Hence $G^{ab}$ is finite, so $\operatorname{rank}(G^{ab})=0$.

Thus the ranks of $G^{ab}$ for $i=1,\ldots,h$ are mutually distinct. 
By Lemma~\ref{cor:2}, the fibrations $f_{R_1^{h-i}R_i}$ $(i=1,\ldots,h)$ are pairwise nonisomorphic.

We finally show the nonorientable case. 
Let $I$, $\mathfrak G^{(j)}$, $\mathfrak G_{2i}$, and $G$ denote the corresponding subgroups of $\Mod(N_{g+2h})$. 

If $g\ge2$, then by the same argument as above, using \cite[Corollary~3.8]{Stukow}, we obtain $\operatorname{rank}(G^{ab}) =
\operatorname{rank}(I^{ab}) +h-i+1$ for $i\leq h-1$, and $\operatorname{rank}(G^{ab}) \le \operatorname{rank}(I^{ab})+1$ for $i=h$. 

Suppose that $g=1$. 
Since $\Mod(N_1^1)$ is trivial, $I$ is trivial. 
For $i\le h-1$, the complement of $U^{(1)}\sqcup\cdots\sqcup U^{(h-i)}\sqcup U_{2i}$ is a projective plane with $h-i+1\ge2$ holes, not an annulus. 
Hence the same argument gives $\operatorname{rank}(G^{ab}) = h-i+1$. 
For $i=h$, the boundary curve $\delta$ bounds a M\"obius band, so $t_\delta=1$ in $\Mod(N_{1+2h})$. 
As in the achiral case with $g=0$ and $i=h$, $G^{ab}$ is a finite cyclic group, and hence $\operatorname{rank}(G^{ab})=0$.

Thus the ranks of $G^{ab}$ for $i=1,\ldots,h$ are mutually distinct. By Lemma~\ref{cor:2}, the fibrations $f_{R_1^{h-i}R_i}$ $(i=1,\ldots,h)$ are pairwise nonisomorphic. 
\end{proof}

\begin{thm}\label{thm:100}
For an integer $h>0$, let $f:X \to \mathbb{S}^2$ be a genus-$g$ achiral Lefschetz fibration with a section $\sigma$ of self-intersection $-(h-1)$ (resp. $h-1$), and let 
\[ t_{\tilde{v}_n}^{\varepsilon_n} \cdots t_{\tilde{v}_1}^{\varepsilon_1} =t_{\delta}^{h-1} \quad (\text{resp. } t_{\tilde{v}_n}^{\varepsilon_n} \cdots t_{\tilde{v}_1}^{\varepsilon_1} =t_{\delta}^{-h+1}) \] 
be a lift of its monodromy factorization in $\Mod(\Sigma_g^1)$. 
Then the section sum $f_+: X \sharp_{\sigma,\tau_2^+} W_{h} \to \mathbb{S}^2$ (resp. $f_-: X \sharp_{\sigma,\tau_2^-} W_{h} \to \mathbb{S}^2$) of $f$ and $\mathfrak{g}_h$, which is a genus-$(g+h)$ achiral Lefschetz fibration, admits a section of self-intersection $0$ and the following lift of its monodromy factorization:
\begin{align*}
&t_{\tilde{c}_{2h}} t_{\tilde{c}_{2h}}^{-1} \cdots t_{\tilde{c}_4} t_{\tilde{c}_4}^{-1} t_{\tilde{c}_2} t_{\tilde{c}_2}^{-1} \cdot 
t_{\tilde{c}_{2h+1}} \cdots t_{\tilde{c}_3} t_{\tilde{c}_1} \cdot
t_{\tilde{\tilde{c}}_1}^{-1} t_{\tilde{\tilde{c}}_3}^{-1} \cdots t_{\tilde{\tilde{c}}_{2h+1}}^{-1} \cdot t_{\tilde{v}_n}^{\varepsilon_n} \cdots t_{\tilde{v}_1}^{\varepsilon_1} = t_{\delta_1}^0, \\
&(\mathrm{resp.} \ t_{\tilde{c}_{2h}} t_{\tilde{c}_{2h}}^{-1} \cdots t_{\tilde{c}_4} t_{\tilde{c}_4}^{-1} t_{\tilde{c}_2} t_{\tilde{c}_2}^{-1} \cdot 
t_{\tilde{\tilde{c}}_{2h+1}} \cdots t_{\tilde{\tilde{c}}_3} t_{\tilde{\tilde{c}}_1} \cdot t_{\tilde{c}_1}^{-1} t_{\tilde{c}_3}^{-1} \cdots t_{\tilde{c}_{2h+1}}^{-1} \cdot t_{\tilde{v}_n}^{\varepsilon_n} \cdots t_{\tilde{v}_1}^{\varepsilon_1} = t_{\delta_1}^0)
\end{align*}
in $\Mod(\Sigma_{g+h}^1)$. 
Moreover, $X \sharp_{\sigma,\tau_2^+} W_{h}$ (resp. $X \sharp_{\sigma,\tau_2^-} W_{h}$) is diffeomorphic to $X\sharp (\mathbb{S}^2\times \mathbb{S}^2)$. 

The above statement remains valid when $f$ is a nonorientable Lefschetz fibration. In this case, $f_+$ and $f_-$ are genus-$(g+2h)$ nonorientable Lefschetz fibrations. 
\end{thm}
\begin{proof}
We prove only the case of $f_+$; the case of $f_-$ is similar. 

By concatenating a lift of a monodromy factorization of $f$ with the lift \eqref{trivial5} of the monodromy factorization of $\mathfrak{g}_h$, we immediately obtain the required lift of a monodromy factorization of $f_+$. 
Hence, $f_+$ admits a section of self-intersection $0$. 

Consider a handle decomposition of $\Sigma_{g+h}$ containing the disk bounded by $\delta_1$, as shown in the upper part of Figure~\ref{fig9}. 
We see that the curve $\tilde{c}_{2h+1}$ is obtained by band-summing the curve $\tilde{\tilde{c}}_{2h+1}$ with the separating curve $s_g$ (see the lower part of Figure~\ref{fig9}). 
Moreover, for each $i=0,1,\ldots,h-1$, the curve $\tilde{\tilde{c}}_{2i+1}$ is also obtained by band-summing the curve $\tilde{c}_{2i+1}$ with $s_g$. 
(The same is true for $i=h$, although we will not use this fact.)
From this observation, the Kirby diagram for $X \sharp_{\sigma,\tau_2^+} W_{h}$ obtained from the handle decomposition of $\Sigma_{g+h}$ and the lift of a monodromy factorization of $f_+$ contains the subdiagram illustrated in Figure~\ref{fig14} for $h=3$. 
Here, by abuse of notation, we use the same symbol to denote both the lift of a vanishing cycle and the attaching circle of the corresponding $2$-handle. 
(We see that the attaching circle corresponding to the curve $\tilde{
\tilde{c}}_{2h+1}$ in Figure~\ref{fig14} can be identified from the lower part of Figure~\ref{fig9}.) 
Note that in the case of $h=1$, we regard $\tilde{c}_1 = \tilde{\tilde{c}}_3$ and $\tilde{\tilde{c}}_1=\tilde{c}_3$. 
For each $i=1,2,\ldots,h$, slide the $(-1)$-framed $2$-handle for $t_{\tilde{c}_{2i}}$ over the $1$-framed $2$-handle for $t_{\tilde{c}_{2i}}^{-1}$. 
Since the attaching circles of these handles lie on adjacent parallel levels, Lemma~\ref{lem:10} yields the subdiagram shown in Figure~\ref{fig15}. 
Note that the pairs of $1$- and $2$-handles for $t_{\tilde{c}_{2i}}^{-1}$ $(i=1,2,\ldots,h)$ have been canceled.  
Next, slide $\tilde{c}_{2h+1}$ over $\tilde{\tilde{c}}_{2h+1}$, as indicated by the arrow in Figure~\ref{fig15}. 
The resulting subdiagram is shown in Figure~\ref{fig16}. 
After canceling the pairs of $1$- and $2$-handles for $t_{\tilde{c}_{2i-1}}$ $(i=1,2,\ldots,h)$, we obtain the subdiagram shown in Figure~\ref{fig17}. 
The resulting framing of $\tilde{\tilde{c}}_{2h+1}$ is $-h+1$.
Moreover, Lemma~\ref{lem:10} gives the subdiagram shown in Figure~\ref{fig18}, which contains $h$ $0$-framed unknots. 
Here, slide $\tilde{\tilde{c}}_{2h-1}$ over $\tilde{c}_{2h+1}$, as indicated by the arrow in Figure~\ref{fig18}. 
Since the attaching circles $\tilde{\tilde{c}}_{2h-1}$ and $\tilde{c}_{2h+1}$ pass through every $1$-handle of $\mathbb{D}^2\times\Sigma_g$ parallel to the attaching circles of the $0$-framed $2$-handles of $\mathbb{D}^2\times\Sigma_{g+h}$, the resulting subdiagram is shown in Figure~\ref{fig19}, which has $h+1$ $0$-framed unknots. 
Similarly, by sliding $\tilde{\tilde{c}}_{2h-3},\ldots,\tilde{\tilde{c}}_{3},\tilde{\tilde{c}}_{1}$ over $\tilde{c}_{2h+1}$ in this order, we obtain the subdiagram shown in Figure~\ref{fig20}, which contains $2h$ $0$-framed unknots. 
By sliding the original $0$-framed attaching circle over $\tilde{c}_{2h+1}$, as indicated by the arrow in Figure~\ref{fig20} and Lemma~\ref{lem:10}, we obtain the subdiagram shown in Figure~\ref{fig21}, which has $2h$ $0$-framed unknots and a Hopf link with framings $0$ and $0$. 
Therefore, after canceling the pairs of $3$- and $2$-handles for $t_{\tilde{\tilde{c}}_{2i-1}}$ $(i=1,2,\ldots,h)$ and $3$- and $2$-handles for $t_{\tilde{c}_{2i}}$ $(i=1,2,\ldots,h)$, we obtain the Kirby diagram for $X \sharp (\mathbb{S}^2\times \mathbb{S}^2)$, which completes the proof. 

\begin{figure}[ht]
\centering
\includegraphics[scale=.15]{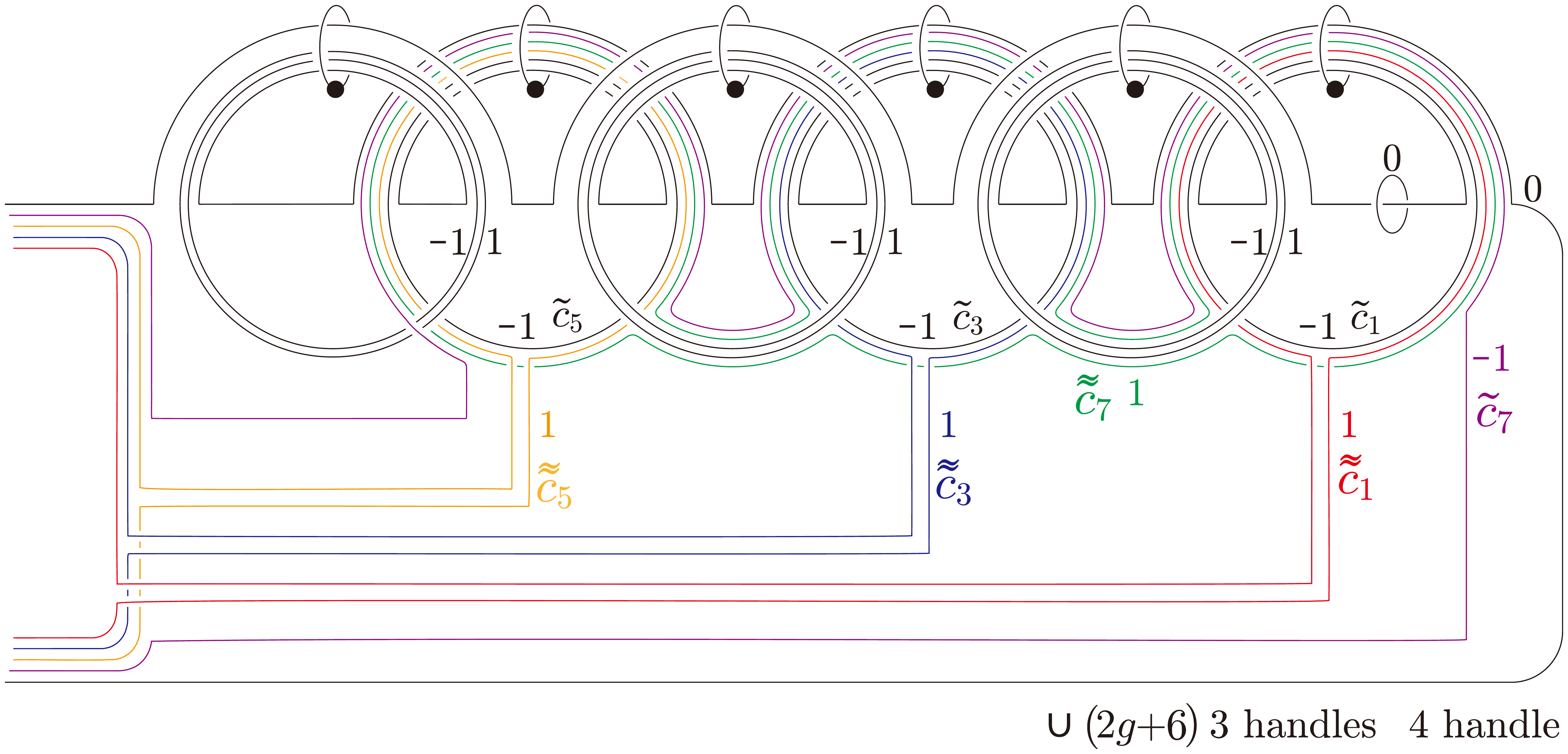}
\caption{The subdiagram for $X \sharp_{\sigma,\tau_2^+} W_{h}$ for $h=3$, I.}
\label{fig14}
\end{figure} 

\begin{figure}[ht]
\centering
\includegraphics[scale=.15]{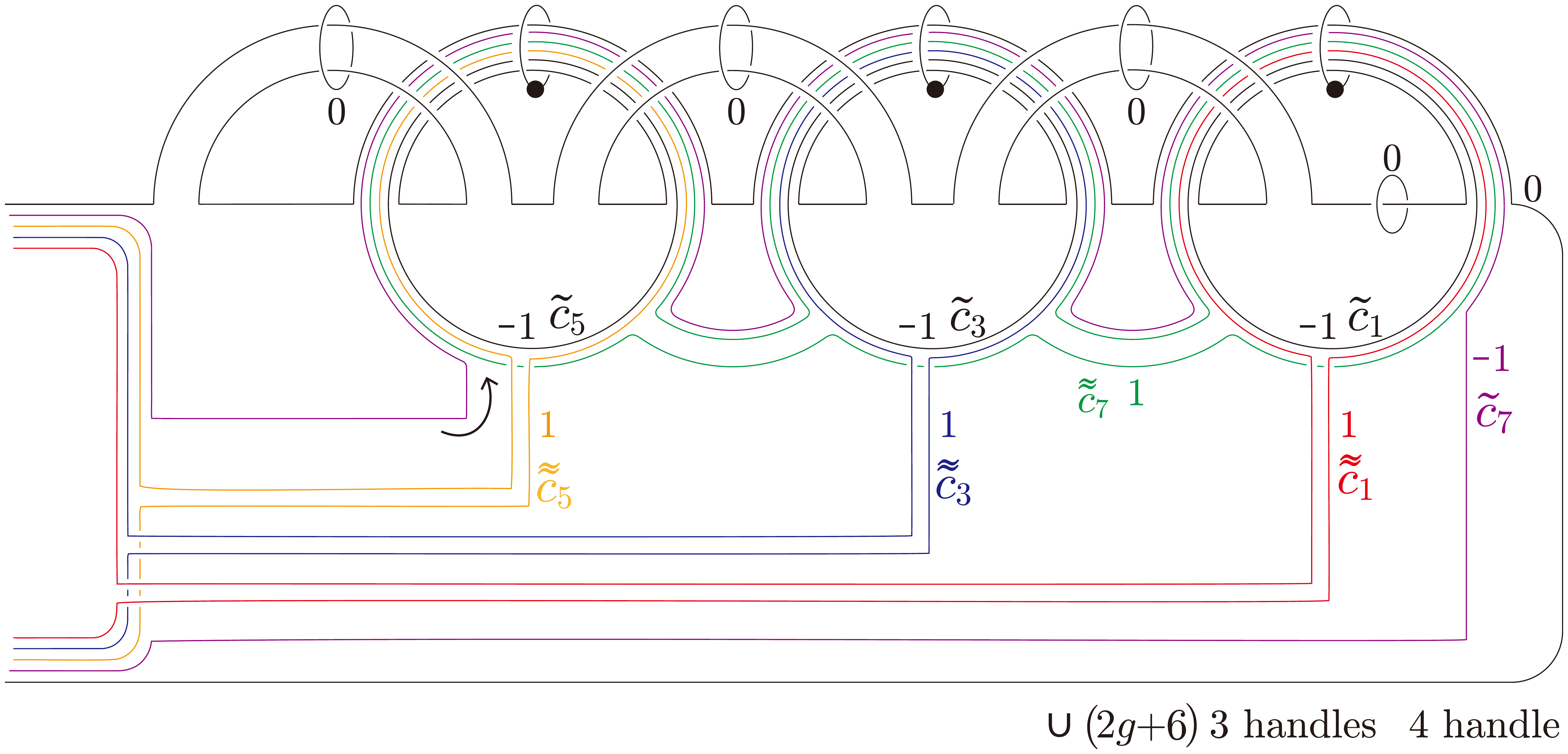}
\caption{The subdiagram for $X \sharp_{\sigma,\tau_2^+} W_{h}$ for $h=3$, I\hspace{-1.2pt}I.}
\label{fig15}
\end{figure}

\begin{figure}[ht]
\centering
\includegraphics[scale=.15]{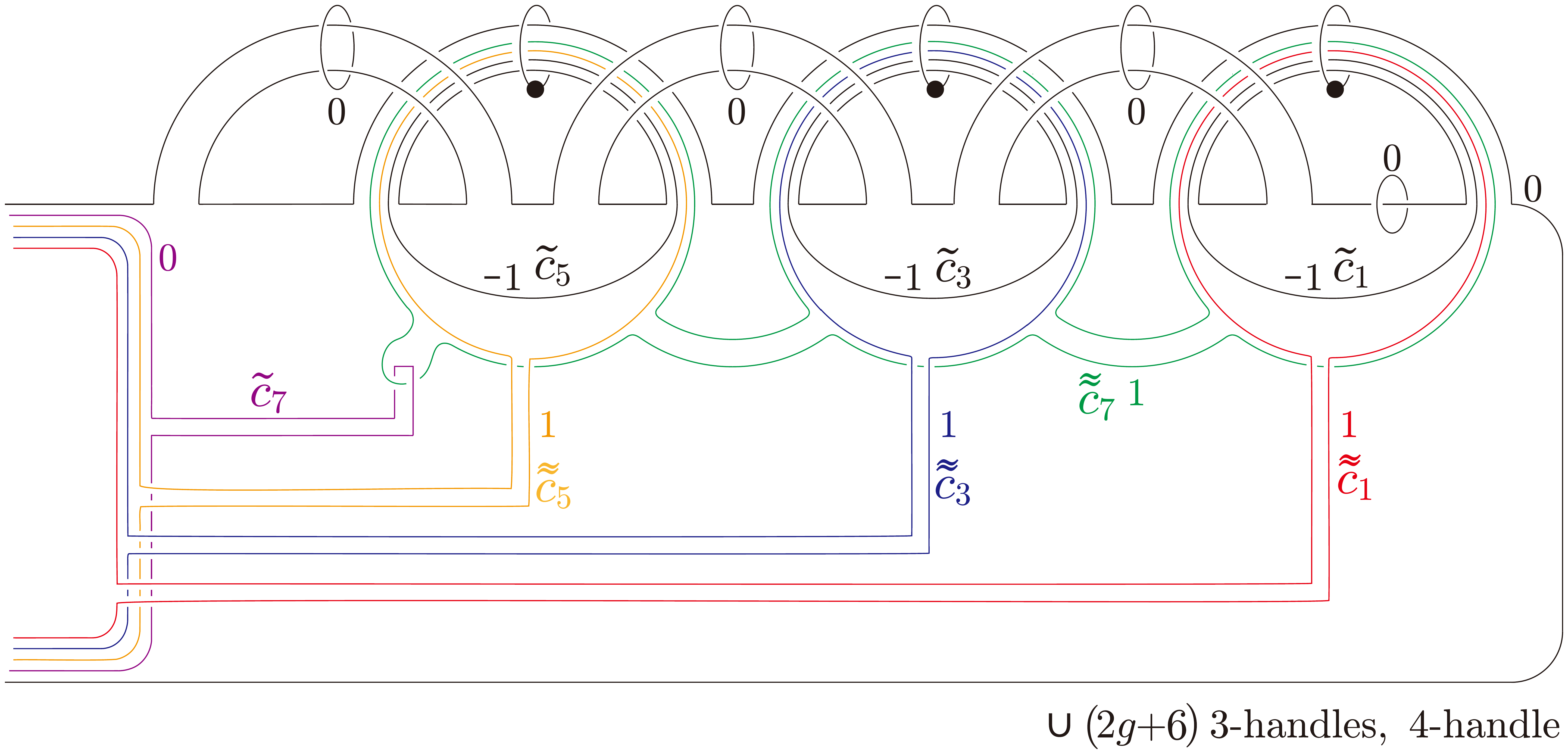}
\caption{The subdiagram for $X \sharp_{\sigma,\tau_2^+} W_{h}$ for $h=3$, I\hspace{-1.2pt}I\hspace{-1.2pt}I.}
\label{fig16}
\end{figure}

\begin{figure}[ht]
\centering
\includegraphics[scale=.15]{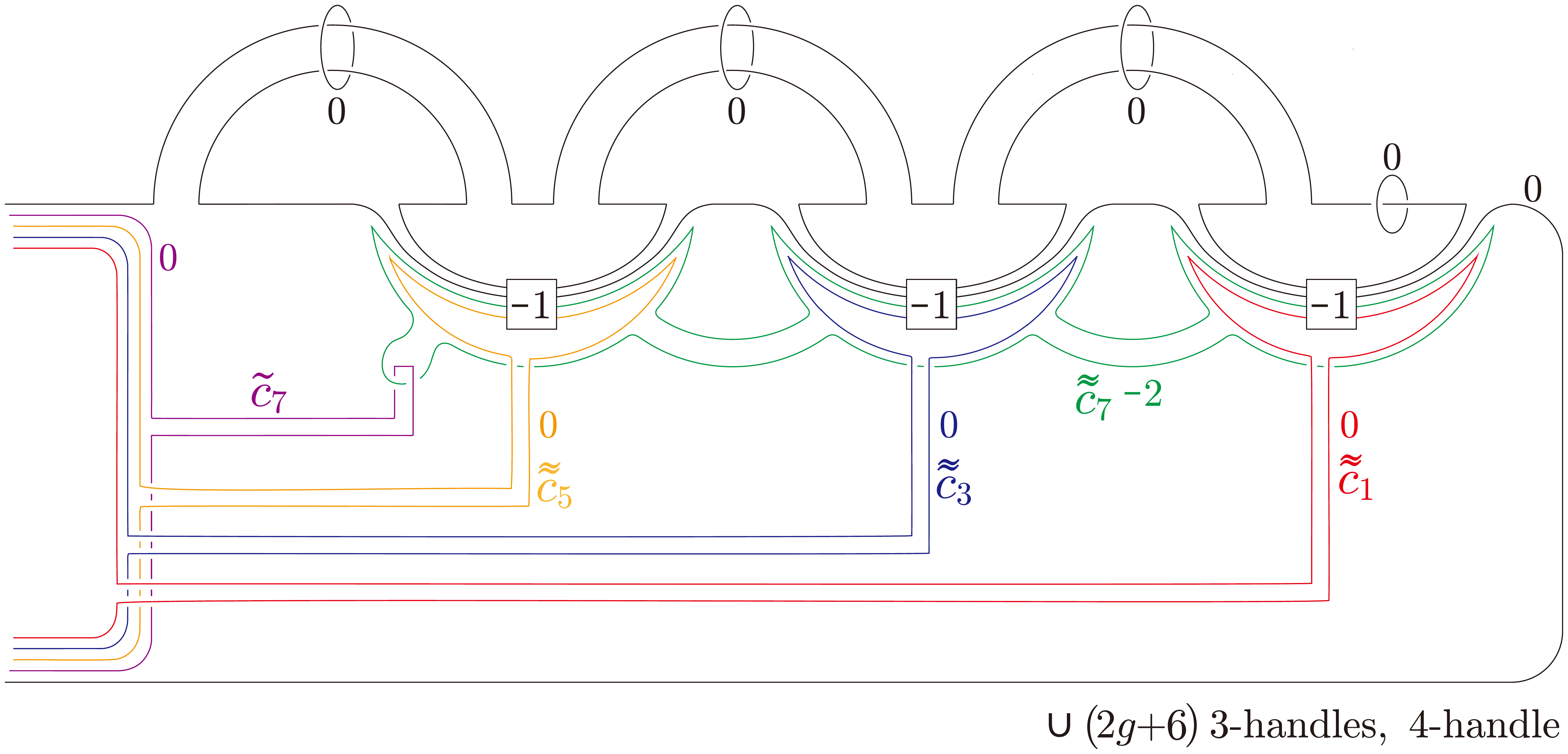}
\caption{The subdiagram for $X \sharp_{\sigma,\tau_2^+} W_{h}$ for $h=3$, I\hspace{-1.2pt}V.}
\label{fig17}
\end{figure}

\begin{figure}[ht]
\centering
\includegraphics[scale=.15]{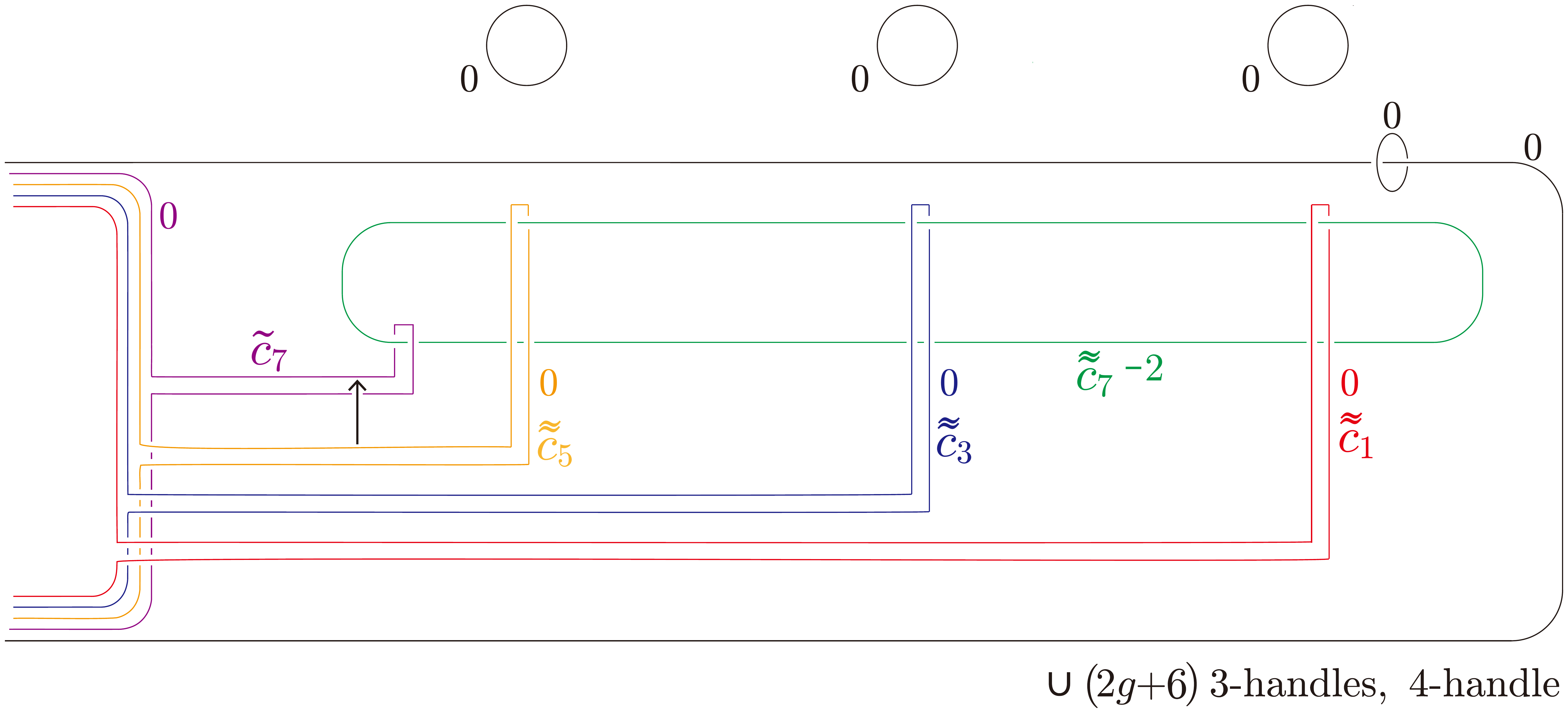}
\caption{The subdiagram for $X \sharp_{\sigma,\tau_2^+} W_{h}$ for $h=3$, V.}
\label{fig18}
\end{figure}

\begin{figure}[ht]
\centering
\includegraphics[scale=.15]{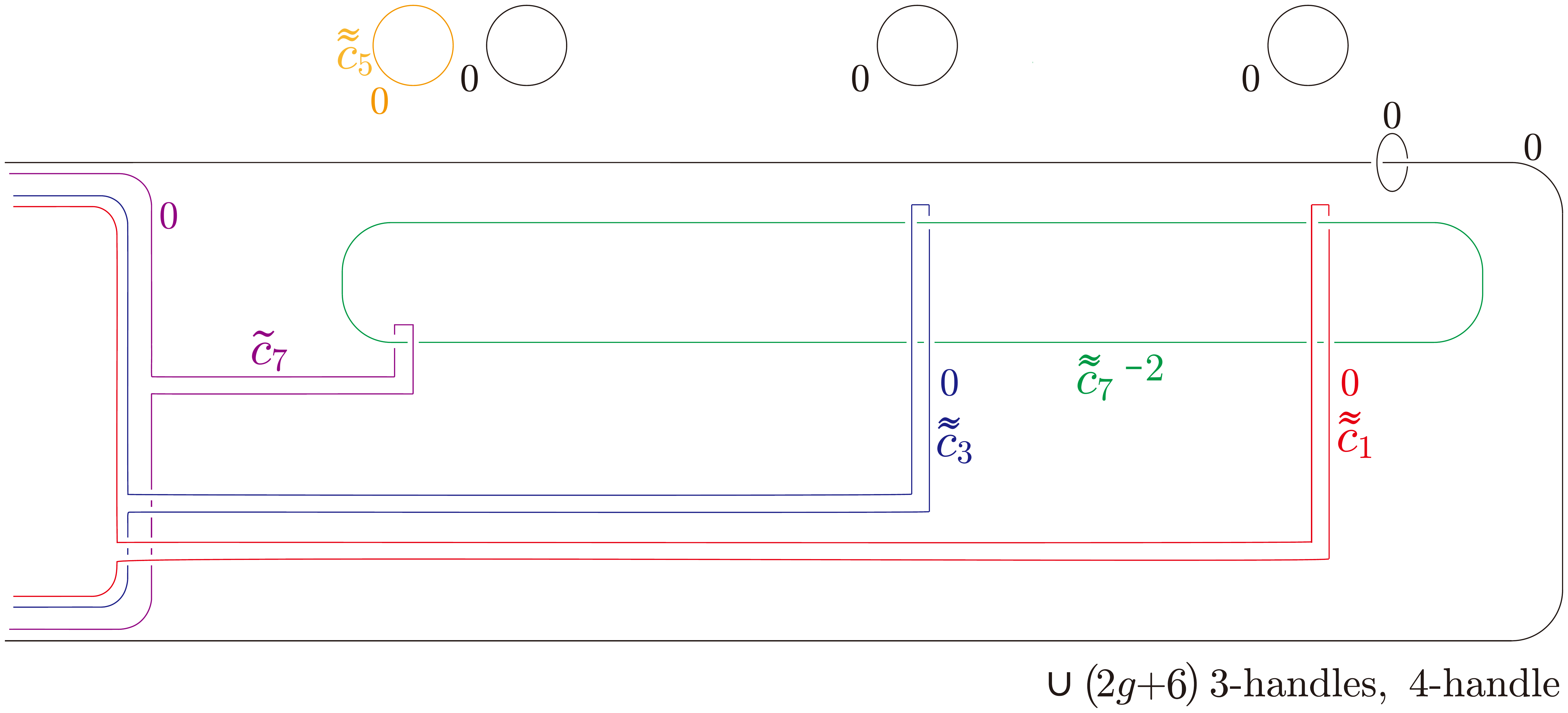}
\caption{The subdiagram for $X \sharp_{\sigma,\tau_2^+} W_{h}$ for $h=3$, V\hspace{-1.2pt}I.}
\label{fig19}
\end{figure}

\begin{figure}[ht]
\centering
\includegraphics[scale=.15]{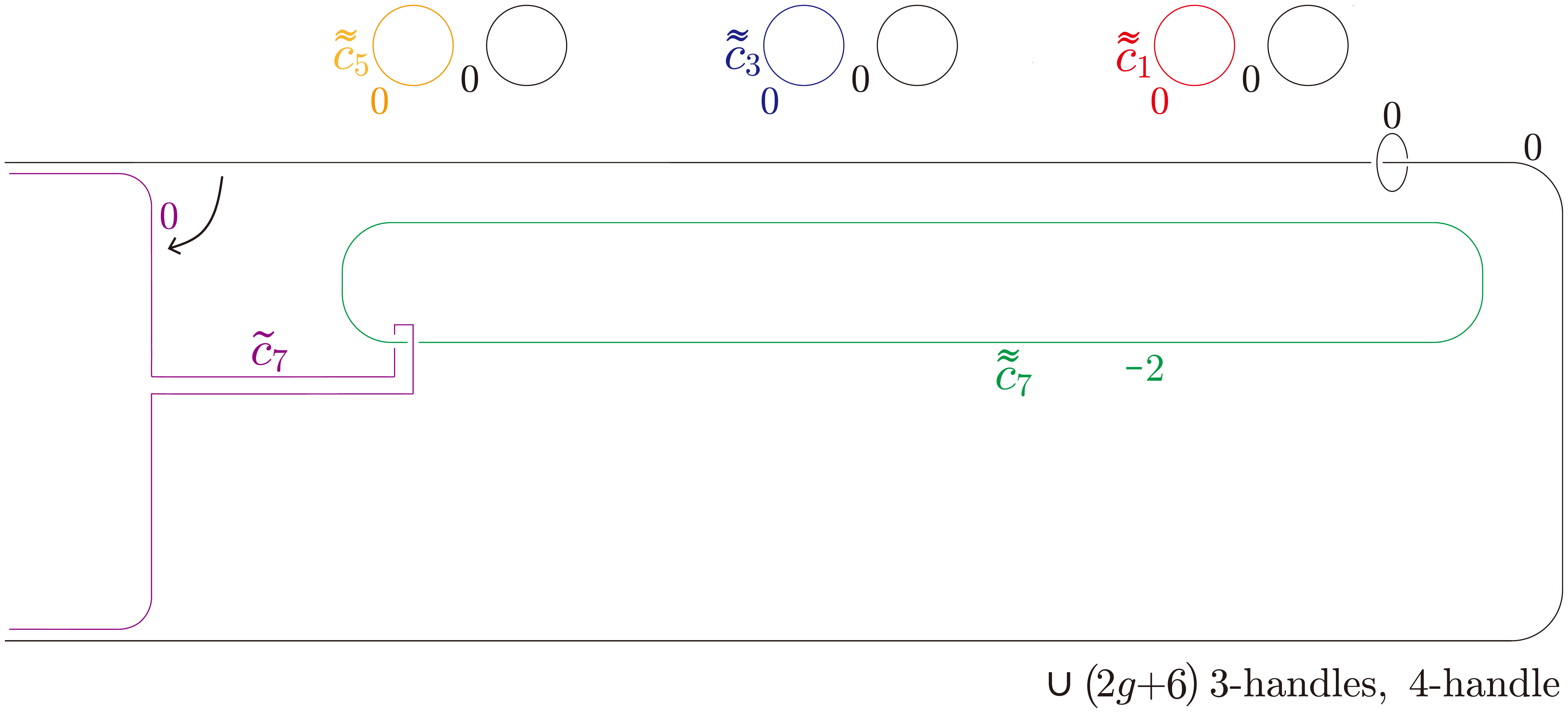}
\caption{The subdiagram for $X \sharp_{\sigma,\tau_2^+} W_{h}$ for $h=3$, V\hspace{-1.2pt}I\hspace{-1.2pt}I.}
\label{fig20}
\end{figure}

\begin{figure}[ht]
\centering
\includegraphics[scale=.15]{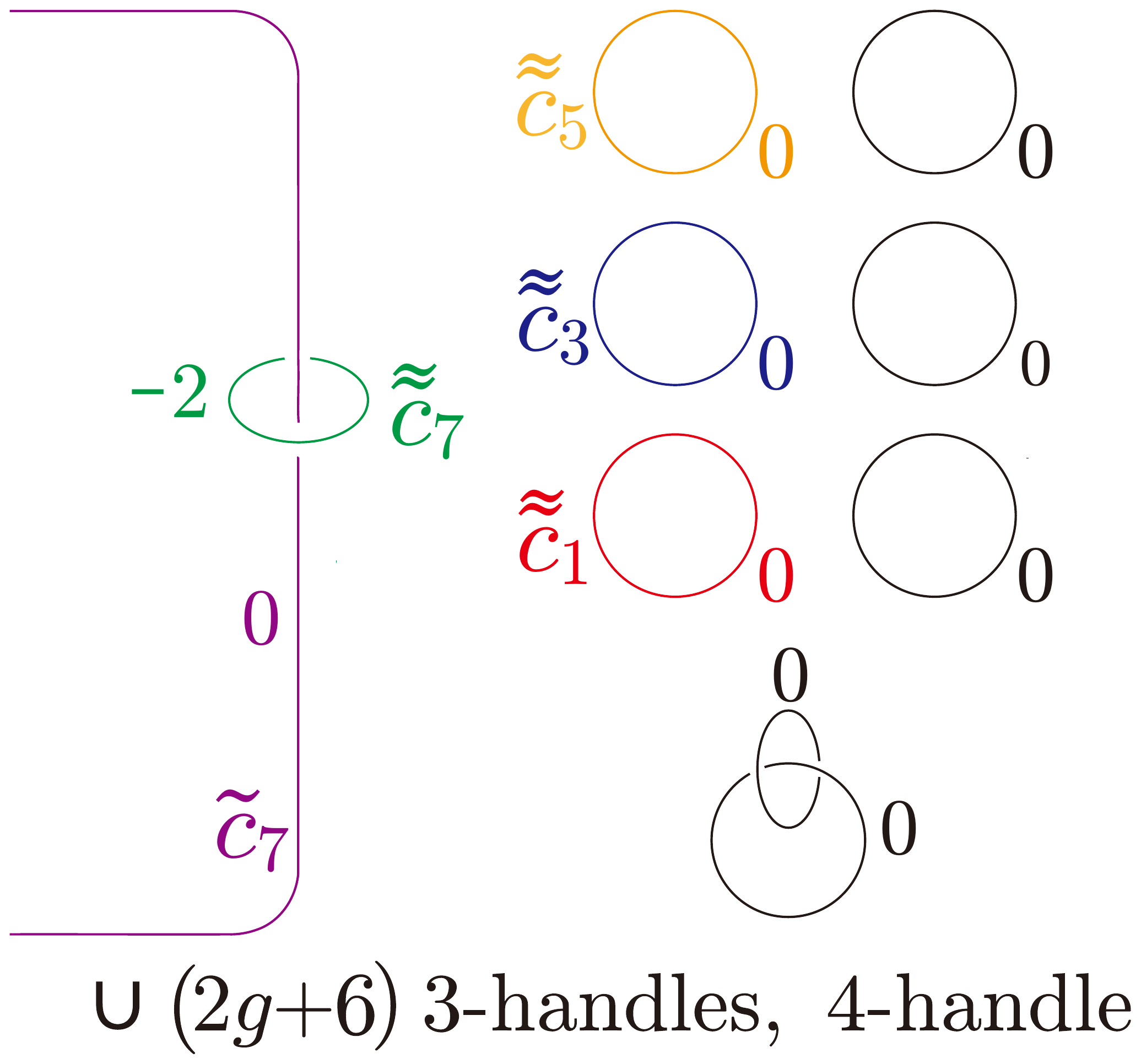}
\caption{The subdiagram for $X \sharp_{\sigma,\tau_2^+} W_{h}$ for $h=3$, V\hspace{-1.2pt}I\hspace{-1.2pt}I\hspace{-1.2pt}I.}
\label{fig21}
\end{figure}
\end{proof}

We are now in a position to prove Theorem~B. 
\begin{proof}[Proof of Theorem~B]
Let $f:X \to \mathbb{S}^2$ be a genus-$g$ achiral Lefschetz fibration with a section $\sigma$. 
Set $k=|\sigma^2|+1$. 
By Theorem~\ref{thm:100}, taking the section sum of $f$ and $\mathfrak{g}_k$ yields a genus-$(g+k)$ achiral Lefschetz fibration
$f':X\sharp(\mathbb{S}^2\times\mathbb{S}^2) \to\mathbb{S}^2$ with a section of self-intersection $0$. 
Moreover, for every integer $h\geq2$, Corollary~\ref{cor:1} gives $h$ pairwise nonisomorphic genus-$(g+k+h)$ achiral Lefschetz fibrations
$f'_{R_1^{h-i}R_i}: X\sharp(\mathbb{S}^2\times\mathbb{S}^2) \to\mathbb{S}^2$ for $i=1,\ldots,h$. 
The proof for the nonorientable case is similar,
which completes the proof. 
\end{proof}

\begin{figure}[ht]
\centering
\includegraphics[scale=.37]{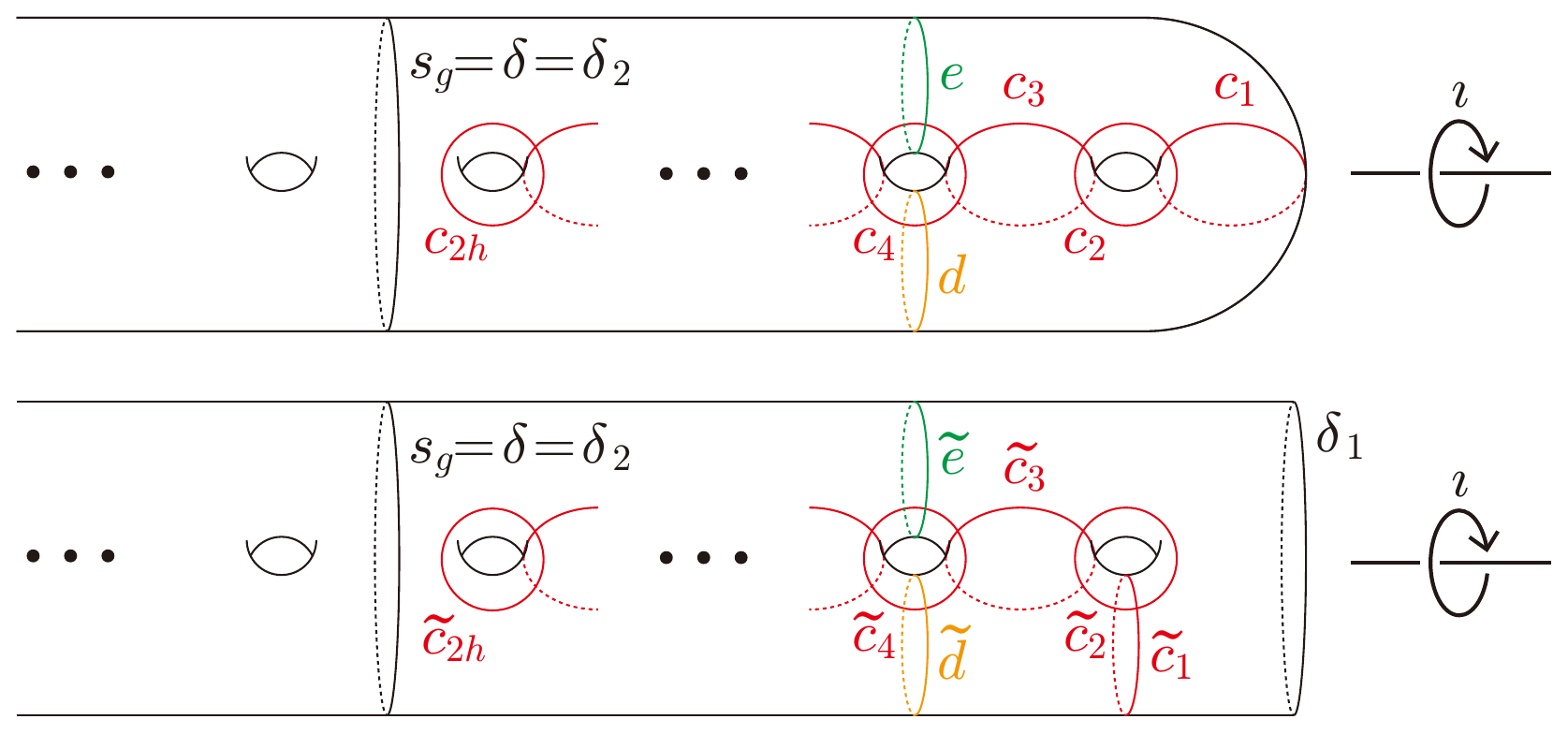}
\caption{The simple closed curves $d$ and $e$ on $\Sigma_{g+h}$.}
\label{fig10}
\end{figure}

Let $d,e$ (resp. $\tilde{e},\tilde{d}$) be the simple closed curves on $\Sigma_{g+h}$
(resp. $\Sigma_{g+h}^1$) as in the upper (resp. lower) part of Figure~\ref{fig10} for $h\geq 2$. 
For each integer $m\geq 1$, we define a
nonseparating simple closed curve $e_m$ on $\Sigma_{g+h}$ (resp. $\tilde{e}_m$ on $\Sigma_{g+h}^1$) by 
\[
e_m=(t_d t_e^{-1})^m(c_4)=t_d^m t_e^{-m}(c_4) \quad (\mathrm{resp.} \ \tilde{e}_m = t_{\tilde{d}}^m t_{\tilde{e}}^{-m} (\tilde{c}_4)).
\]

The following theorem is the main ingredient in the proof of Theorem~C.
\begin{thm}\label{thm:4}
Assume that $g\geq 1$. 
Let $f_{R_h}:X \to \mathbb{S}^2$ be the genus-$(g+h)$ achiral Lefschetz fibration obtained from $f$ as in Theorem~\ref{thm:3}, and let $f_{e_m}:X_{e_m}\to\mathbb{S}^2$ be the genus-$(g+h)$ achiral Lefschetz fibration such that the lift of its monodromy factorization is $t_{\tilde{e}_m}t_{\tilde{e}_m}^{-1}=t_{\delta_1}^0$ in $\Mod(\Sigma_{g+h}^1)$ for each integer $m\geq 1$. 
For every integer $h\ge g+1$, the fiber sum $f_{m} : X\sharp_F X_{e_m} \to \mathbb{S}^2$ of $f_{R_h}$ and $f_{e_m}$ has the following properties: 
\begin{itemize}
\item $X\sharp_F X_{e_m}$ is diffeomorphic to $X \sharp (\mathbb{S}^2\times \mathbb{S}^2)$; 
\item the fibrations $f_m$ are pairwise nonisomorphic; and 
\item  in $\Mod(\Sigma_{g+h}^1)$, a lift of a monodromy factorization of $f_m$ is 
\[t_{\tilde{e}_m}t_{\tilde{e}_m}^{-1} \cdot t_{\tilde{c}_{2h}} t_{\tilde{c}_{2h}}^{-1} \cdots t_{\tilde{c}_2} t_{\tilde{c}_2}^{-1} t_{\tilde{c}_1} t_{\tilde{c}_1}^{-1} \cdot  t_{\tilde{v}_n}^{\varepsilon_n}\cdots t_{\tilde{v}_1}^{\varepsilon_1} = t_{\delta_1}^0.\]
\end{itemize}
\end{thm}

With an additional assumption, Theorem~\ref{thm:4} can be improved. 
Let $\Sigma$ denote either $\Sigma_{g+h}$ or $\Sigma_{g+h}^1$, and let $\iota$ be the hyperelliptic involution of $\Sigma$ as shown in Figure~\ref{fig10}. 
We say that a curve $c$ on $\Sigma$ is \emph{symmetric} if $c=\iota(c)$. 
\begin{thm}\label{thm:5}
Assume that $g\geq 1$. 
In the notation of Theorem~\ref{thm:4}, if each $\tilde{v}_i$ is separating or symmetric, then the assumption $h \geq g+1$ can be replaced by $h \geq 2$. 
\end{thm}

\begin{proof}[Proofs of Theorems~\ref{thm:4} and~\ref{thm:5}]
The lift of the monodromy factorization of $f_m$ is an immediate consequence of Theorem~\ref{thm:3} and the monodromy formula for fiber sums.

Consider a handle decomposition of $\Sigma_{g+h}$ containing the disk bounded by $\delta_1$, as shown in the upper part of Figure~\ref{fig9}, and the Kirby diagram of $X\sharp_F X_{e_m}$ obtained from the lift of the monodromy factorization of $f_m$ together with this handle decomposition. 
For each curve $\tilde{c}$ appearing in the lifts of the monodromy factorizations of $\mathfrak{f}_h$ and $f_{e_m}$, slide the $(-1)$-framed $2$-handle for $t_{\tilde{c}}$ over the $1$-framed $2$-handle for $t_{\tilde{c}}^{-1}$. 
Since the attaching circles of these handles lie on adjacent parallel levels, the resulting Kirby diagram is obtained from that of $\mathbb{D}^2\times\Sigma_{g+h}$ by attaching a $0$-framed $2$-handle along the section of $f_m$, a $(-\varepsilon_i)$-framed $2$-handle for each $\tilde{v}_i$ ($i=1,\ldots,n$), and a $1$-framed $2$-handle with a $0$-framed meridian for each of $\tilde{c}_1,\ldots,\tilde{c}_{2h},\tilde{e}_m$. 
Hence, by Lemma~\ref{lem:10}, the Kirby diagram contains the subdiagram illustrated in Figure~\ref{fig11} for $m=3$. 
(We see that the attaching circle corresponding to the curve $\tilde{e}_m = t_{\tilde{d}}^{m} t_{\tilde{e}}^{-m} (\tilde{c}_4)$ in Figure~\ref{fig11} can be identified from the curves $\tilde{d}$ and $\tilde{e}$ in Figure~\ref{fig12}.) 
Since the $1$-framed $2$-handle for $t_{\tilde{e}_m}$ has a $0$-framed meridian, Lemma~\ref{lem:10} yields the subdiagram illustrated in Figure~\ref{fig6} for $m=3$. 
By Lemma~\ref{lem:12}, the manifold $X\sharp_F X_{e_m}$ is diffeomorphic to $X \sharp (\mathbb{S}^2 \times \mathbb{S}^2)$. 
\begin{figure}[ht]
\centering
\includegraphics[scale=.30]{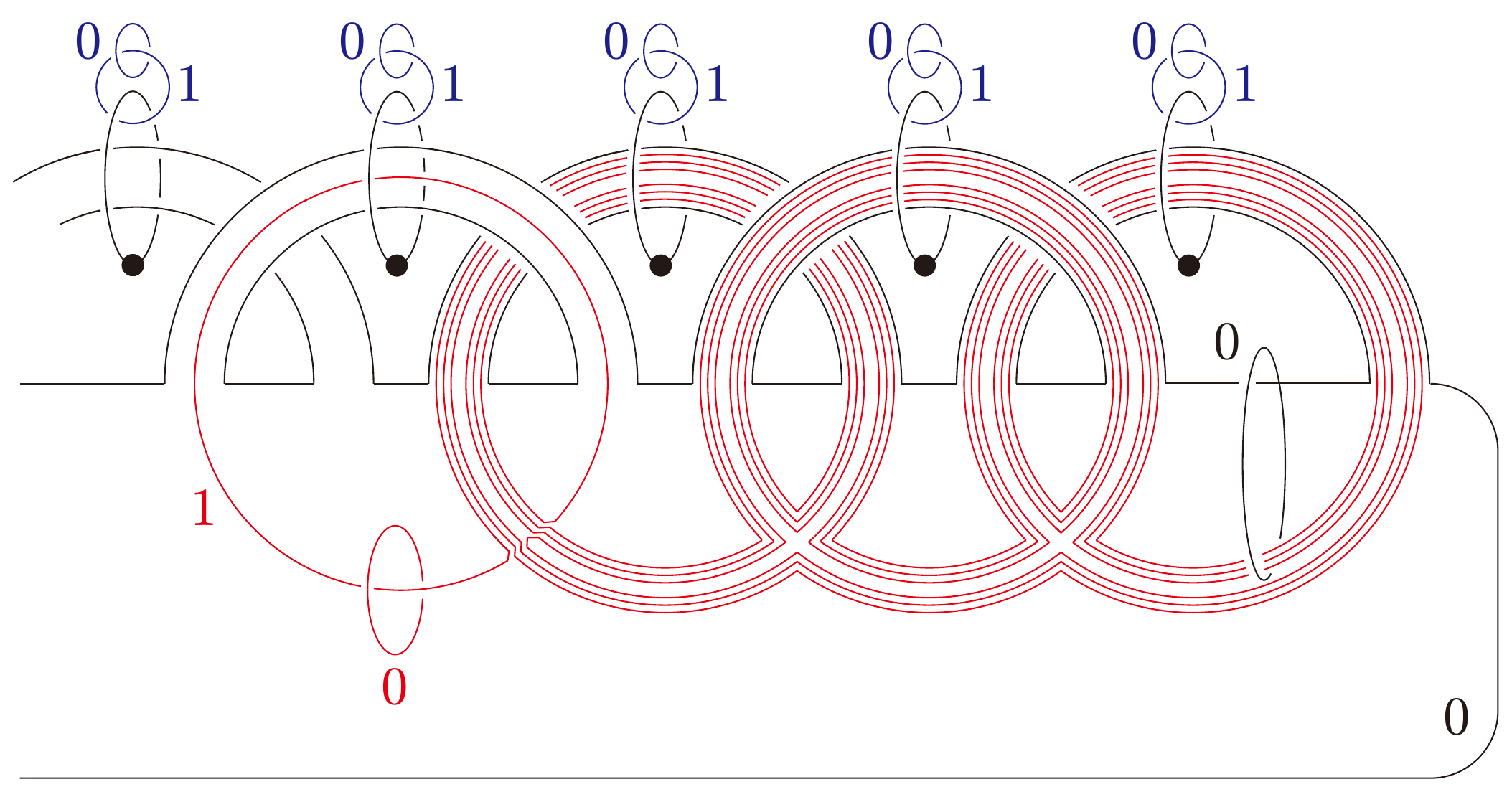}
\caption{The subdiagram of the Kirby diagram of $X\sharp_F X_{e_m}$ for $m=3$.} 
\label{fig11}
\end{figure}
\begin{figure}[ht]
\centering
\includegraphics[scale=.35]{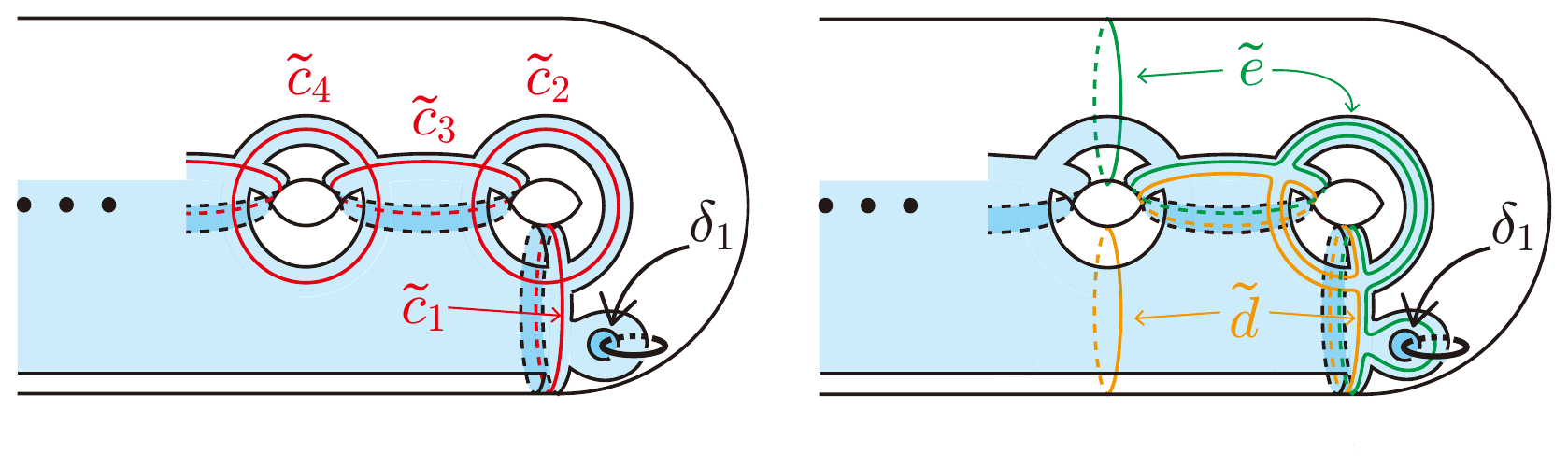}
\caption{The curves $d$ and $e$ on $\Sigma_{g+h}^1$ for a handle decomposition of $\Sigma_{g+h}^1$.} 
\label{fig12}
\end{figure}

Let $H_m$ be the subgroup of $\Mod(\Sigma_{g+h})$ generated by the Dehn twists about the vanishing cycles of $f_m$, that is, 
\[H_m = \langle t_{\tilde{v}_1},\ldots,t_{\tilde{v}_n}, t_{c_1},\ldots,t_{c_{2h}}, t_{e_m} \rangle. \]
By Proposition~\ref{prop:2} (resp. Proposition~\ref{prop:1}) in the next section, in the setting of Theorem~\ref{thm:4} (resp. Theorem~\ref{thm:5}), the subgroup $H_{m_1}$ is not conjugate to $H_{m_2}$ in $\Mod(\Sigma_{g+h})$ whenever $m_1\neq m_2$.

This completes the proof.
\end{proof}

We now prove Theorem~C. 
\begin{proof}[Proof of Theorem~C]
Let $f:X \to \mathbb{S}^2$ be a genus-$g$ achiral Lefschetz fibration with a section $\sigma$. 
Set $k=|\sigma^2|+1$. 
By Theorem~\ref{thm:100}, taking the section sum of $f$ and $\mathfrak{g}_k$ yields a genus-$(g+k)$ achiral Lefschetz fibration
$f' : X\sharp(\mathbb{S}^2\times\mathbb{S}^2) \to\mathbb{S}^2$ with a section of self-intersection $0$. 
For every integer $h\geq g+k+1$, Theorem~\ref{thm:4} gives infinitely many pairwise nonisomorphic genus-$(g+k+h)$ achiral Lefschetz fibrations
$f'_m : X\sharp2(\mathbb{S}^2\times\mathbb{S}^2) \to\mathbb{S}^2$ by fiber summing $f'_{R_h}$ and $f_{e_m}$, which completes the proof.  
\end{proof}

\section{Nonconjugacy of Monodromy Subgroups}\label{Nonconjugacy}
To complete the proof of Theorems~\ref{thm:4} and~\ref{thm:5}, we show Propositions~\ref{prop:1} and~\ref{prop:2} below. 

Let $c_1,c_2,\ldots,c_{2h},d,e,s_g$ be the simple closed curves on $\Sigma_{g+h}$ as in the upper part of Figure~\ref{fig10}, where $s_g$ separates $\Sigma_{g+h}$ into two surfaces $\Sigma_{g}^1$ and $\Sigma_h^1$. 
Consider some simple closed curves $\tilde{v}_1,\tilde{v}_2,\ldots,\tilde{v}_n$ in $\Sigma_{g}^1$. 
For an integer $m$, we set 
\begin{align*}
&e_m=(t_d t_e^{-1})^m(c_4) = t_d^m t_e^{-m}(c_4); \\
&G_m=\langle t_{c_1},t_{c_2},\ldots,t_{c_{2h}}, t_{e_m} \rangle; \\
&I=\langle t_{\tilde{v}_1},t_{\tilde{v}_2},\ldots,t_{\tilde{v}_n} \rangle; \, \mathrm{and} \\
&H_m = \langle I, G_m \rangle. 
\end{align*}
For any $m$, $G_m$ (resp. $I$) is a subgroup of $\Mod(\Sigma_{h}^1)$ (resp. $\Mod(\Sigma_{g}^1)$). 
Moreover, by \cite[Theorem~3.18]{FM}, we regard $\Mod(\Sigma_g^1)$ and $\Mod(\Sigma_h^1)$ as subgroups of $\Mod(\Sigma_{g+h})$ via the inclusion homomorphisms for $g\geq 1$ and $h\geq 1$.

\begin{prop}\label{prop:1}
Let $h\geq 2$ and $g\geq 1$. 
Suppose that each of $\tilde{v}_1,\tilde{v}_2,\ldots,\tilde{v}_n$ is a symmetric or separating simple closed curve on $\Sigma_{g}^1$. 
If $m_1\neq m_2$ and $m_1,m_2\geq 1$, then $H_{m_1}$ is not conjugate to $H_{m_2}$ in $\Mod(\Sigma_{g+h})$. 
\end{prop}

\begin{prop}\label{prop:2}
Suppose that $h \geq g+1 \geq 2$. 
If $m_1\neq m_2$ and $m_1,m_2\geq 1$, then $H_{m_1}$ is not conjugate to $H_{m_2}$ in $\Mod(\Sigma_{g+h})$. 
\end{prop}

\subsection{Proof of Proposition~\ref{prop:1}}\label{proofprop:1}
We give the proof of Proposition~\ref{prop:1}. 
The argument is based on that of \cite{LS}. 
To prove Proposition~\ref{prop:1}, we use the \emph{Johnson homomorphism} \cite{Joh80} (see also \cite[Section 6.6]{FM})
\begin{align*}
\tau:\mathcal{I}_{g}\rightarrow(\wedge^{3}H_1(\Sigma_g;\mathbb{Z}))/H_1(\Sigma_g;\mathbb{Z}), 
\end{align*}
where $\mathcal{I}_{g}$ is the \emph{Torelli group} of $\Sigma_g$, which is the kernel of the symplectic representation 
$\Mod(\Sigma_{g})\to \mathrm{Sp}(2g,\mathbb{Z}) \subset \mathrm{Aut} H_1(\Sigma_g;\mathbb{Z})$, 
and $H_1(\Sigma_g;\mathbb{Z})$ denotes the first integral homology group of $\Sigma_g$. 
For a symplectic basis $x_{1},y_{1},\dots,x_{g},y_{g}$ of $H_1(\Sigma_g;\mathbb{Z})$, the embedding $H_1(\Sigma_g;\mathbb{Z}) \hookrightarrow\wedge^{3}H_1(\Sigma_g;\mathbb{Z})$ is given by
\begin{equation}
c\mapsto\left(\sum_{i=1}^{g}x_{i}\wedge y_{i}\right)\wedge c. 
\end{equation}

An element $\phi$ in $\Mod(\Sigma_g)$ induces the action $\phi_\star$ on $\wedge^{3}H_1(\Sigma_g;\mathbb{Z})$ via the action $\phi_\ast$ on $H_1(\Sigma_g;\mathbb{Z})$. 
The following naturality property of $\tau$ is repeatedly used in the proof: for any $\phi\in \Mod(\Sigma_{g})$ and any $f\in\mathcal{I}_{g}$, 
\begin{align*}
\tau(\phi f \phi^{-1})=\phi_{\star}(\tau(f)). 
\end{align*}
The following elements lie in $\ker\tau$:
\begin{itemize}
\item Dehn twists about separating curves (see \cite{FM}), and  
\item Elements in $\SMod(\Sigma_g) \cap \mathcal{I}_g$, 
\end{itemize}
where $\SMod(\Sigma_g)$ is the \emph{hyperelliptic mapping class group}, which is the centralizer of $\iota$ in $\Mod(\Sigma_g)$. 
(Recall that the Dehn twist $t_c$ about a symmetric curve $c$ belongs to $\SMod(\Sigma_g)$.) 
In fact, for an element $\phi$ in $\SMod(\Sigma_g) \cap \mathcal{I}_g$ and the hyperelliptic involution $\iota$ in $\SMod(\Sigma_g)$, we have $\tau(\phi) = \tau(\iota \phi \iota^{-1}) = \iota_\star \tau(\phi) = -\tau(\phi)$ since $\iota_\ast = -\mathrm{id}$ on $H_1(\Sigma_g;\mathbb{Z})$. 
This gives $\tau(\phi)=0$.

\begin{figure}[ht]
\centering
\includegraphics[scale=.35]{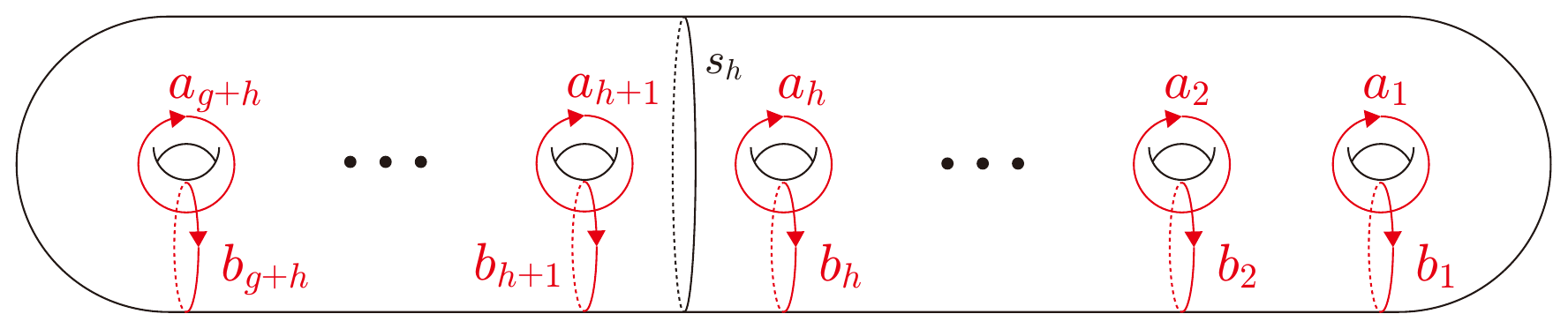}
\caption{A symplectic basis $a_1,b_1,\ldots,a_{g+h},b_{g+h}$ of $H$.} 
\label{fig13}
\end{figure}

We investigate the image $\tau(H_m \cap \mathcal{I}_{g+h})$ of $H_m \cap \mathcal{I}_{g+h}$ under the Johnson homomorphism $\tau$. 
For $H=H_1(\Sigma_{g+h};\mathbb{Z})$, let $a_1,b_1,\ldots,a_{g+h},b_{g+h}$ be a symplectic basis of $H$ as in Figure~\ref{fig13}, and set 
\begin{align*}
w = a_1\wedge a_2 \wedge b_1 \in (\wedge^{3}H)/H. 
\end{align*}

Lemmas~\ref{lemma:5} and~\ref{lemma:6} below are needed to prove Proposition~\ref{prop:1}. 
\begin{lem}\label{lemma:5}
Let $h\geq 2$ and $g\geq 1$. 
For any integer $m>0$, \[H_m\cap \mathcal{I}_{g+h} = \langle H_0 \cap \mathcal{I}_{g+h}, \psi t_{c_4}^{-1}t_{e_m} \psi^{-1} \mid \psi \in H_0 \rangle.\] 
\end{lem}
\begin{proof}
It is well-known that any bounding pair map, that is, the product of Dehn twists along a pair of disjoint homologous nonseparating curves, expressed as $t_x t_y^{-1}$, is in $\mathcal{I}_{g+h}$ (see \cite{FM}). 
Hence, $t_dt_e^{-1}$ and its conjugates are in $\mathcal{I}_{g+h}$ by the normality of $\mathcal{I}_{g+h}$ in $\Mod(\Sigma_{g+h})$. 
Hence, $t_{c_4}^{-1}t_{e_m} = t_{c_4}^{-1}(t_dt_e^{-1})^m t_{c_4} (t_dt_e^{-1})^{-m}$ lies in $\mathcal I_{g+h}$.
Since $H_m$ contains $H_0$ and $t_{c_4}^{-1}t_{e_m}$, $H_m\cap \mathcal{I}_{g+h}$ contains $\langle H_0 \cap \mathcal{I}_{g+h}, \psi t_{c_4}^{-1}t_{e_m} \psi^{-1} \mid \psi \in H_0 \rangle$. 

Let $x$ be an element in $H_m \cap \mathcal{I}_{g+h}$. 
Since $x$ is in $H_m$, there are some elements $\ell_1,\ell_2,\ldots,\ell_k$ in $H_0$ and some integers $m_1,m_2,\ldots,m_k$ such that 
\begin{align*}
x &= \ell_1 (t_{c_4}^{-1}t_{e_m})^{m_1} \ell_2 (t_{c_4}^{-1}t_{e_m})^{m_2} \cdots \ell_k (t_{c_4}^{-1}t_{e_m})^{m_k} \\
&= \left(\prod_{i=1}^k \ell_1 \ell_2 \cdots \ell_i (t_{c_4}^{-1}t_{e_m})^{m_i} \ell_i^{-1} \cdots \ell_2^{-1} \ell_1^{-1} \right) \cdot \ell_1\ell_2\cdots \ell_k. 
\end{align*}
Each $\ell_1 \cdots \ell_i (t_{c_4}^{-1}t_{e_m})^{m_i} \ell_i^{-1} \cdots \ell_1^{-1}$ is in  $\mathcal{I}_{g+h}$, and $x$ is in $\mathcal{I}_{g+h}$. 
Therefore, $\ell_1 \cdots \ell_k$ is also in $\mathcal{I}_{g+h}$, especially in $H_0 \cap \mathcal{I}_{g+h}$. 
This means that $\langle H_0 \cap \mathcal{I}_{g+h}, \psi t_{c_4}^{-1}t_{e_m} \psi^{-1} \mid \psi \in H_0 \rangle$ contains $H_m\cap \mathcal{I}_{g+h}$, which completes the proof. 
\end{proof}

\begin{lem}\label{lemma:6}
Let $h\geq 2$ and $g\geq 1$. 
For any integer $m>0$, the image $\tau(H_m \cap \mathcal{I}_{g+h})$ is contained in $\langle \psi_\star (mw) \mid \psi \in \Mod(\Sigma_{g+h}) \rangle \left(\subset m \left( \wedge^3 H \right) / H \right)$. 
 Moreover, the class $mw$ is nonzero and is contained in $\tau(H_m \cap \mathcal{I}_{g+h})$.
\end{lem}
\begin{proof}
Since $(\wedge^3 H) / H$ is a free abelian group and $w$ is an element of a $\mathbb{Z}$-basis of it (see, for example, \cite[Lemma 4.4]{LS}), it follows that $mw \neq 0$ for any integer $m>0$.

By \cite[pp. 195-196]{FM}, we have $\tau(t_d t_e^{-1}) = a_1 \wedge b_1 \wedge b_2$, and the naturality of $\tau$ gives 
\begin{align*}
\tau(t_{c_4}^{-1}(t_dt_e^{-1})^m t_{c_4} (t_dt_e^{-1})^{-m}) &= m((t_{c_4})_\star^{-1} \cdot \tau(t_dt_e^{-1}) - \tau(t_dt_e^{-1})) \\
&= m(a_1 \wedge b_1 \wedge (t_{c_4})_\ast^{-1}(b_2) - a_1 \wedge b_1 \wedge b_2) \\ 
& = m(a_1 \wedge a_2 \wedge b_1) = mw.
\end{align*}
Since $t_{c_4}^{-1} (t_dt_e^{-1})^m t_{c_4} (t_dt_e^{-1})^{-m}$ is in $H_m \cap \mathcal{I}_{g+h}$ (see the proof of Lemma~\ref{lemma:5}), the class $mw$ is in $\tau(H_m \cap \mathcal{I}_{g+h})$. 

Note that the Dehn twist about a symmetric curve is in $\SMod(\Sigma_{g+h})$. 
Since $H_0$ is generated by Dehn twists about symmetric or separating curves, the relation $t_{\phi(c)}=\phi t_c\phi^{-1}$ implies that every element $\psi\in H_0\cap\mathcal I_{g+h}$ can be written as $\psi=\phi_1\phi_2$, where $\phi_1$ is a product of Dehn twists
about separating curves and $\phi_2\in\SMod(\Sigma_{g+h})$.
Since $\phi_1\in\ker\tau$ and $\psi\in\mathcal I_{g+h}$, we have $\phi_2\in\SMod(\Sigma_{g+h})\cap\mathcal I_{g+h}$. 
Thus, $\tau(\psi)=0$. 
By the naturality of $\tau$ and Lemma~\ref{lemma:5}, we obtain
\begin{align*}
\tau(H_m \cap \mathcal{I}_{g+h}) &= \langle \psi_\star(\tau(t_{c_4}^{-1} (t_dt_e^{-1})^m t_{c_4} (t_dt_e^{-1})^{-m})) \mid \psi \in H_0 \rangle \\
&\subset \langle \psi_\star (mw) \mid \psi \in \Mod(\Sigma_{g+h}) \rangle, 
\end{align*}
which completes the proof. 
\end{proof}

We now prove Proposition~\ref{prop:1}. 
\begin{proof}[Proof of Proposition~\ref{prop:1}]
Suppose that there is an element $\phi \in \Mod(\Sigma_{g+h})$ such that $H_{m_2} = \phi H_{m_1} \phi^{-1}$ in $\Mod(\Sigma_{g+h})$. 
Then, the normality of $\mathcal{I}_{g+h}$ in $\Mod(\Sigma_{g+h})$ implies that $H_{m_2} \cap \mathcal{I}_{g+h} = \phi (H_{m_1} \cap \mathcal{I}_{g+h}) \phi^{-1}$ in $\Mod(\Sigma_{g+h})$. 
The naturality of $\tau$ and Lemma~\ref{lemma:6} give  
\begin{align*}
\tau(H_{m_2} \cap \mathcal{I}_{g+h}) = \phi_\star(\tau(H_{m_1} \cap \mathcal{I}_{g+h})) \subset 
\langle \psi_\star(m_1w) \mid \psi \in \Mod(\Sigma_{g+h}) \rangle.
\end{align*}
Since $w$ is an element of a $\mathbb Z$-basis for a free abelian group $(\wedge^3 H) / H$ (see, for example, \cite[Lemma 4.4]{LS}), the class $w$ is primitive. 
By Lemma~\ref{lemma:6}, the class $m_2w$ lies in 
$\tau(H_{m_2}\cap\mathcal I_{g+h})$, which is contained in $m_1((\wedge^3H)/H)$. 
Since $w$ is primitive, this implies that $m_1$ divides $m_2$. 
By interchanging $m_2$ and $m_1$, we see that $m_2$ also divides $m_1$ (i.e., $m_1 = m_2$), which completes the proof. 
\end{proof}

By setting $I=\{\mathrm{id}\}$ (i.e., $H_m=G_m$), Proposition~\ref{prop:1} gives the following: 
\begin{cor}\label{cor:7}
Let $h\geq 2$ and $g\geq 1$. 
If $m_1\neq m_2$ and $m_1,m_2\geq 1$, then $G_{m_1}$ is not conjugate to $G_{m_2}$ in $\Mod(\Sigma_{g+h})$. 
\end{cor}

\subsection{Proof of Proposition~\ref{prop:2}}\label{proofprop:2}
To prove Proposition~\ref{prop:2}, we show Lemmas~\ref{lemma:3} and~\ref{lemma:4}. 
\begin{lem}\label{lemma:3}
Suppose that $h\geq g+1\geq 2$. 
If there is an element $\phi$ in $\Mod(\Sigma_{g+h})$ such that $H_{m_2} = \phi H_{m_1}\phi^{-1}$, then $\phi(\Sigma_h^1)=\Sigma_h^1$, and hence $\phi(\Sigma_{g}^1)=\Sigma_{g}^1$. 
Moreover, the two subgroups $\phi I \phi^{-1} \cap \langle G_{m_2}, \phi G_{m_1} \phi^{-1} \rangle$ and $I \cap \langle G_{m_2}, \phi G_{m_1} \phi^{-1} \rangle$ of $\Mod(\Sigma_{g+h})$ are contained in the subgroup $\langle t_{s_g} \rangle$ of $\Mod(\Sigma_{g+h})$. 
\end{lem}
\begin{proof}
The lemma follows once we show that $\phi(s_g)=s_g$, since
$\phi(\Sigma_h^1)\in\{\Sigma_g^1,\Sigma_h^1\}$ and the former is
impossible for $h\ge g+1$. 

Suppose that $\phi(s_g)\neq s_g$.
If $\phi(s_g) \cap \Sigma_{h}^1 = \emptyset$, then $\phi(s_g)$ is contained in $\Sigma_{g}^1$, that is, $\phi(s_g)$ is a separating curve in $\Sigma_{g}^1$. 
Since $\phi(s_g)$ separates $\Sigma_{g+h}$ into $\phi(\Sigma_{g}^1)$ and $\phi(\Sigma_{h}^1)$, we see that either $\phi(\Sigma_{g}^1)$ or $\phi(\Sigma_h^1)$ is a subsurface of $\Sigma_{g}^1$. 
However, both cases lead to a contradiction: the former implies $\phi(s_g) = s_g$ (contradicting the assumption), and the latter contradicts $g+1 \leq h$.
Thus, we must have $\phi(s_g) \cap \Sigma_h^1 \neq \emptyset$. 
Since the regular neighborhood $N(c_1\cup c_2 \cup \cdots \cup c_{2h})$ is isotopic to $\Sigma_h^1$, there is an integer $i$ with $1\leq i\leq 2h$ such that $c_i \cap \phi(s_g) \neq \emptyset$ (i.e., the simple closed curves $c_i$ and $\phi(s_g)$ intersect). 
This implies that $t_{c_i}(\phi(s_g)) \neq \phi(s_g)$. 
Here, since the curves corresponding to the Dehn twist generators in $H_{m_1}$ are disjoint from $s_g$, their images under $\phi$ are disjoint from $\phi(s_g)$. 
Together with the assumption that $H_{m_2}=\phi H_{m_1} \phi^{-1} = \langle \phi I \phi^{-1}, \phi G_{m_1} \phi^{-1} \rangle$ and the relation $\phi t_c \phi^{-1} = t_{\phi(c)}$, this implies that $f(\phi(s_g)) = \phi(s_g)$ for every $f$ in $H_{m_2}$. 
However, $t_{c_i}$ is in $G_{m_2}$ by the definition of $G_{m_2}$, and therefore in $H_{m_2}$. 
This contradicts the fact that every element of $H_{m_2}$
fixes $\phi(s_g)$.
Thus, $\phi(s_g) \cap \Sigma_h^1 \neq \emptyset$ is also impossible. 
Therefore, the assumption that $\phi(s_g) \neq s_g$ cannot hold, which implies $\phi(s_g) = s_g$ and completes the proof of the former part. 

We show the latter part. 
Since the images of the curves for the Dehn twist generators of $I$ (resp. $G_{m_1}$) are in $\Sigma_{g}^1 =\phi(\Sigma_{g}^1)$ (resp. $\Sigma_h^1 = \phi(\Sigma_h^1)$), we have that $\phi I \phi^{-1}$ (resp. $\phi G_{m_1} \phi^{-1}$) is contained in $\Mod(\Sigma_{g}^1)$ (resp. $\Mod(\Sigma_h^1)$) by the relation $\phi t_c \phi^{-1} = t_{\phi(c)}$. 
In particular, $\langle G_{m_2},\phi G_{m_1} \phi^{-1} \rangle$ is also contained in $\Mod(\Sigma_h^1)$. 
If $f\in\Mod(\Sigma_g^1)\cap\Mod(\Sigma_h^1)$, then its image under the cutting homomorphism is trivial on both components. 
Hence $f\in\langle t_{s_g}\rangle$ by \cite[Proposition~3.20]{FM}.
Thus, $\Mod(\Sigma_g^1)\cap\Mod(\Sigma_h^1) =\langle t_{s_g}\rangle$.
Consequently, 
\begin{align*}
\phi I\phi^{-1}
\cap\langle G_{m_2},\phi G_{m_1}\phi^{-1}\rangle
&\subset\langle t_{s_g}\rangle,\\
I\cap\langle G_{m_2},\phi G_{m_1}\phi^{-1}\rangle
&\subset\langle t_{s_g}\rangle,
\end{align*}
which completes the proof. 
\end{proof}

\begin{lem}\label{lemma:4}
Suppose that $h\geq g+1\geq 2$. 
If there is an element $\phi$ in $\Mod(\Sigma_{g+h})$ such that $H_{m_2} = \phi H_{m_1}\phi^{-1}$, then $G_{m_2} = \phi G_{m_1} \phi^{-1}$. 
\end{lem}
\begin{proof}
Let $f$ be an element of $G_{m_2}$. 
Therefore, $f$ is in $H_{m_2} = \phi H_{m_1} \phi^{-1} = \langle \phi I \phi^{-1}, \phi G_{m_1} \phi^{-1} \rangle$. 
Since the curves corresponding to the Dehn twist generators of $\phi I \phi^{-1}$ are disjoint from those of $\phi G_{m_1} \phi^{-1}$, we can write $f=xy$, where $x$ and $y$ are in $\phi I \phi^{-1}$ and $\phi G_{m_1} \phi^{-1}$, respectively. 
This means that $fy^{-1}$ lies in $\phi I\phi^{-1}\cap\langle G_{m_2},\phi G_{m_1}\phi^{-1}\rangle$. 
Hence, by Lemma~\ref{lemma:3}, $fy^{-1}=t_{s_g}^{\ell}$ for some $\ell\in\mathbb Z$. 
Moreover, the chain relation $t_{s_g} = t_{\phi(s_g)}  = (t_{\phi(c_1)}t_{\phi(c_2)}\cdots  t_{\phi(c_{2h})})^{4h+2}$ and Lemma~\ref{lemma:3} imply that $t_{s_g}\in\phi G_{m_1}\phi^{-1}$. Therefore, $f\in\phi G_{m_1}\phi^{-1}$, so $\phi G_{m_1}\phi^{-1}$ contains $G_{m_2}$.

Let $f$ be an element of $\phi G_{m_1}\phi^{-1}$, and hence of
$\phi H_{m_1}\phi^{-1}=H_{m_2}=\langle I,G_{m_2}\rangle$.
Replacing $\phi I\phi^{-1}$ and $\phi G_{m_1}\phi^{-1}$ in the above argument by
$I$ and $G_{m_2}$, respectively, shows that $f$ is in $G_{m_2}$.
Thus, $G_{m_2}$ contains $\phi G_{m_1}\phi^{-1}$, which completes the proof. 
\end{proof}

We prove Proposition~\ref{prop:2}. 
\begin{proof}[Proof of Proposition~\ref{prop:2}]
If $H_{m_1}$ and $H_{m_2}$ are conjugate in $\Mod(\Sigma_{g+h})$ for $m_1\neq m_2$, then $G_{m_1}$ and $G_{m_2}$ are also conjugate in $\Mod(\Sigma_{g+h})$ by Lemma~\ref{lemma:4}. 
However, $G_{m_1}$ is not conjugate to $G_{m_2}$ for $m_1\neq m_2$ by Corollary~\ref{cor:7}, which leads to a contradiction. 
\end{proof}

\section{Examples and Remarks}\label{exrem}
In this section, we present several basic examples of achiral or nonorientable Lefschetz fibrations admitting a section of self-intersection $0$ and some remarks. 

\subsection{Examples}
As applications of Corollary~\ref{cor:1} and Theorem~\ref{thm:5}, we obtain families of pairwise nonisomorphic Lefschetz fibrations arising from these constructions. 
\begin{ex}\label{ex:1}\textit
The product $\Sigma_g \times \mathbb{S}^2$ admits a trivial genus-$g$ achiral Lefschetz fibration $f$ over $\mathbb{S}^2$ for $g\geq 0$. 
The monodromy factorization of $f$ is simply $\mathrm{id}$ in $\Mod(\Sigma_g)$, and it lifts to $\mathrm{id}=t_\delta^0$ in $\Mod(\Sigma_g^1)$. 
By Corollary~\ref{cor:1}, for any $h\geq 2$, the manifold $\Sigma_g \times \mathbb{S}^2$ admits genus-$(g+h)$ achiral Lefschetz fibrations $f_{R_1^{h-i}R_i}$ for $i=1,\ldots,h$, and these $h$ fibrations are pairwise nonisomorphic. 

Assume that $g\geq 1$. 
Since the monodromy factorization of $f$ satisfies the assumption of Theorem~\ref{thm:5}, it follows that, for $h\ge 2$, $(\Sigma_g\times\mathbb{S}^2)\sharp (\mathbb{S}^2\times\mathbb{S}^2)$ admits genus-$(g+h)$ achiral Lefschetz fibrations $f_{R_h}\sharp_F f_{e_n}$ for $n\geq 1$, and these fibrations are pairwise nonisomorphic. 
For $g=0$, the monodromy factorization of $f_{R_1}$ satisfies the assumption of Theorem~\ref{thm:5}. Hence, for $h\ge 2$, the manifold $(\mathbb{S}^2\times\mathbb{S}^2)\sharp(\mathbb{S}^2\times\mathbb{S}^2)$ admits genus-$(h+1)$ achiral Lefschetz fibrations $f_{R_1R_h}\sharp_F f_{e_n}$ for $n\geq 1$, and these fibrations are pairwise nonisomorphic. 
\end{ex}
The above examples highlight a contrast with the chiral category. 
While Corollary~\ref{cor:1} yields achiral Lefschetz fibrations of arbitrarily large genus on a fixed manifold, an $\mathbb{S}^2$-bundle over $\Sigma_k$ does not admit a genus-$g$ relatively minimal chiral Lefschetz fibration whenever $g\geq 2k-1$ (see \cite{Li}). 
Moreover, various restrictions on the existence of relatively minimal chiral Lefschetz fibrations on rational or ruled surfaces are known (see, for example, \cite{St2,Altunoz,Baykur3,AM}).

\begin{ex}\textit
The product $N_g \times \mathbb{S}^2$ admits a trivial genus-$g$ nonorientable Lefschetz fibration $f^{(0)}$ over $\mathbb{S}^2$ for $g\geq 1$. 
The monodromy factorization of $f^{(0)}$ is simply $\mathrm{id}$ in $\Mod(N_g)$, and it lifts to $\mathrm{id}=t_\delta^0$ in $\Mod(N_g^1)$. 
By Corollary~\ref{cor:1}, for any $h\geq 2$, the manifold $N_g \times \mathbb{S}^2$ admits genus-$(g+2h)$ nonorientable Lefschetz fibrations $f^{(0)}_{R_1^{h-i}R_i}$ for $i=1,\ldots,h$, and these $h$ fibrations are pairwise nonisomorphic. 
\end{ex}

\begin{figure}[ht]
\centering
\includegraphics[scale=.37]{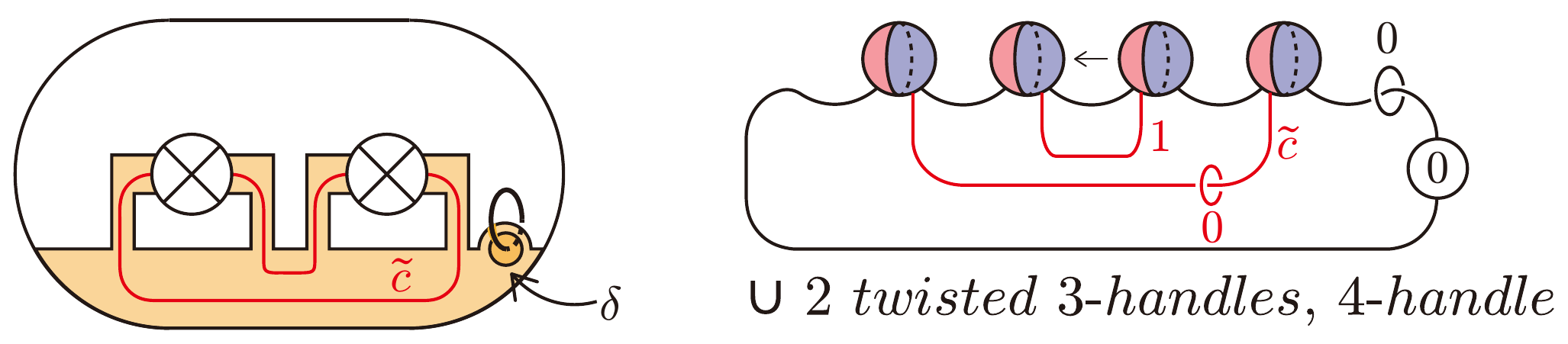}
\caption{Left: the curve $c$ in $N_2^1$ and a handle decomposition of $N_2$ containing the disk bounded by $\delta$. The small unknot passing through the center of the disk corresponds to the section. Right: the Kirby diagram of $X$.} 
\label{fig22}
\end{figure}

\begin{figure}[ht]
\centering
\includegraphics[scale=.37]{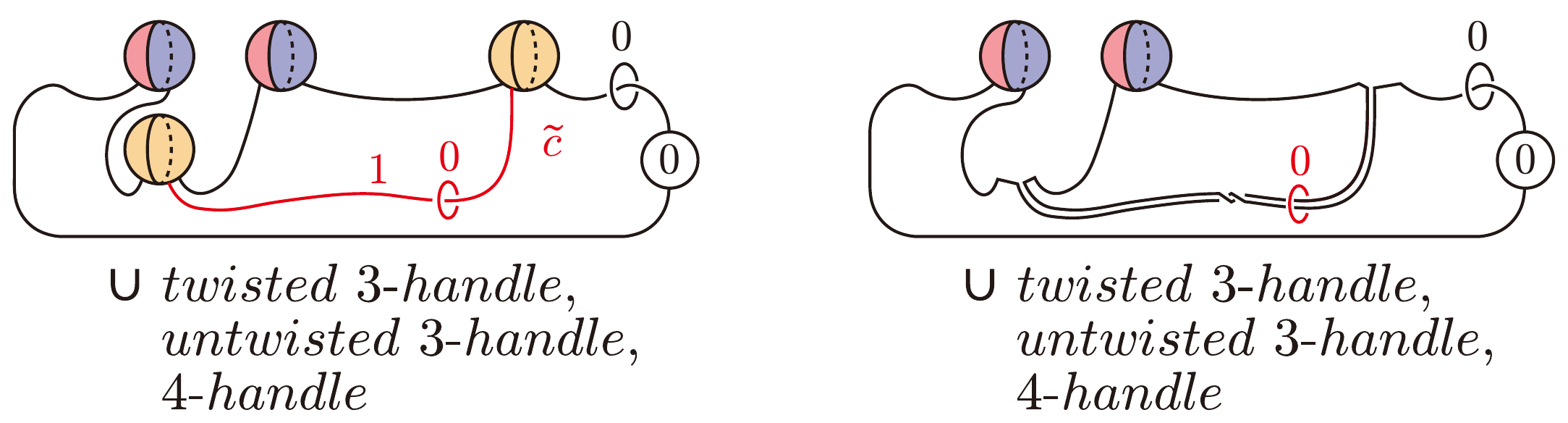}
\caption{The diagrams of $X$.} 
\label{fig23}
\end{figure}

We construct genus-$2$ nonorientable Lefschetz fibrations on $(\mathbb{S}^3 \mathbin{\widetilde{\times}} \mathbb{S}^1) \sharp (\mathbb{S}^2\times\mathbb{S}^2)$ with a section of self-intersection $0$. 
Let $f^{(1)}:X \to \mathbb{S}^2$ be a genus-$2$ Lefschetz fibration with  the lift $t_{\tilde{c}}t_{\tilde{c}}^{-1} = t_\delta^0$ of its monodromy factorization, where $\tilde{c}$ is the simple closed curve
shown on the left-hand side of Figure~\ref{fig22}, in which $N_2^1$
is represented as a $2$-sphere with one hole and two crosscaps. 
Consider a handle decomposition of $N_2$ containing the disk bounded by $\delta$, as shown on the left-hand side of the figure, and the Kirby diagram of $X$ obtained from the lift $t_{\tilde{c}}t_{\tilde{c}}^{-1} = t_\delta^0$ together with the handle decomposition. 
The diagram consists of two twisted $1$-handles and two twisted $3$-handles, the latter being dual to the former. 
Here, a $1$–handle is \emph{twisted} if it forms a copy of $\mathbb{S}^1 \mathbin{\widetilde{\times}} \mathbb{D}^3$, the nonorientable $\mathbb{D}^3$–bundle over $\mathbb{S}^1$, when glued to $\mathbb{D}^4$. 
By sliding the $-1$-framed $2$-handle over the $1$-framed $2$-handle, we obtain the Kirby diagram as shown on the right-hand side of Figure~\ref{fig22}. 
Among the two twisted $1$-handles through which the $1$-framed $2$-handle passes, we slide one over the other. 
Note that sliding a twisted $1$-handle over another twisted $1$-handle changes the former into an untwisted $1$-handle (dually, the corresponding twisted $3$-handle becomes untwisted). 
Therefore, the resulting diagram is shown on the left-hand side of Figure~\ref{fig23}. 
After removing the canceling pair of an untwisted $1$-handle and a $1$-framed $2$-handle, we obtain the diagram shown on the right-hand side of Figure~\ref{fig23}. 
By removing the canceling pair of a $0$-framed $2$-handle and an untwisted $3$-handle, we obtain the Kirby diagram consisting of a $0$-handle, one twisted $1$-handle, a Hopf link with framings $0$ and $0$, one twisted $3$-handle, and a $4$-handle by Lemma~\ref{lem:10}. 
Therefore, $X$ is diffeomorphic to $(\mathbb{S}^3 \mathbin{\widetilde{\times}} \mathbb{S}^1) \sharp (\mathbb{S}^2 \times \mathbb{S}^2)$. 

\begin{ex}\textit
The manifold $(\mathbb{S}^3 \mathbin{\widetilde{\times}} \mathbb{S}^1) \sharp (\mathbb{S}^2 \times \mathbb{S}^2)$ admits a genus-$2$ nonorientable Lefschetz fibration $f^{(1)}$ with a section of self-intersection $0$. 
A lift of a monodromy factorization of $f^{(1)}$ is $t_{\tilde{c}}t_{\tilde{c}}^{-1} = t_\delta^0$, where $\tilde{c}$ is the simple closed curve on $N_2^1$ as in Figure~\ref{fig22}. 
By Corollary~\ref{cor:1}, for any $h\geq 2$, $(\mathbb{S}^3 \mathbin{\widetilde{\times}} \mathbb{S}^1) \sharp (\mathbb{S}^2 \times \mathbb{S}^2)$ admits genus-$(2+2h)$ nonorientable Lefschetz fibrations $f^{(1)}_{R_1^{h-i}R_i}$ for $i=1,\ldots,h$, and these $h$ fibrations are pairwise nonisomorphic. 
\end{ex}

\subsection{Remarks}
We observe that the achiral Lefschetz fibrations in \cite[Corollary~C]{CZ} mentioned in Section~\ref{Intro} can be chosen to admit sections of self-intersection $0$ as follows. 
Let $X$ be a closed oriented $4$-manifold and let $L\subset X$ be a null-homotopic simple closed curve. 
By \cite[Theorem~A]{CZ}, for any framing of $L$, there exists a Lefschetz open book decomposition $f:X\setminus L\to \mathbb{S}^2$ with binding $L$ inducing the framing. 
By its local model near $L$ (see \cite[Definition~4.1]{CZ}), there is a tubular neighborhood $\nu L\cong \mathbb{S}^1\times \mathbb{D}^3$ of $L$ such that
the restriction of $f$ to $\partial(\nu L)\cong \mathbb S^1\times \mathbb{S}^2$ is the projection onto $\mathbb{S}^2$. 
Hence, after surgery along $L$, that is, after replacing $\nu L$ with $\mathbb{D}^2\times \mathbb{S}^2$, the map $f$ extends over $\mathbb{D}^2\times \mathbb{S}^2$ as the projection onto the second factor. 
This gives an achiral Lefschetz fibration over $\mathbb{S}^2$ whose regular fiber is obtained by capping off the page of $f$ with a disk, and $\{0\}\times \mathbb{S}^2$ is a section with trivial normal bundle, regardless of the framing. 
Since $L$ is null-homotopic, the surgered manifold is diffeomorphic to $X\sharp(\mathbb{S}^2\times \mathbb{S}^2)$ or $X\sharp(\mathbb{S}^2\widetilde{\times} \mathbb{S}^2)$, depending on the framing of $L$, and both possibilities occur (see \cite[Proposition~5.2.3]{GS}). 
Similarly, the achiral Lefschetz fibrations in \cite{EF} also admit sections of self-intersection $0$. 

We also note that the achiral Lefschetz fibrations in \cite{EF} and \cite[Corollary~C]{CZ} can be chosen to be relatively minimal, as follows from the constructions in \cite{EF,CZ}.

In contrast to \cite{EF,CZ}, it is not known whether every nonorientable closed $4$-manifold $X$ admits a nonorientable Lefschetz fibration with a section after taking a connected sum with a suitable $4$-manifold. 
If such a fibration exists, Theorem~B can be applied.
Moreover, if it admits a section of self-intersection $0$, one can obtain a result analogous to the first part of Corollary~\ref{cor:CZ}.

The genus-rising operation considered in this paper cannot be defined for arbitrary achiral Lefschetz fibrations. 
For example, $\mathbb{S}^4$ admits only Matsumoto's genus-$1$ achiral Lefschetz fibration (see \cite[Exercise 8.4.15(a)]{GS}). 
Moreover, if a chiral Lefschetz fibration over $\mathbb{S}^2$ with at least one singular fiber admits a section $\sigma$, then $\sigma^2\leq -1$ by results of Stipsicz \cite{St} and Smith \cite{Smith2}. 
Hence the section-sum construction used in Theorem~A cannot be applied in the chiral category. 
In this sense, Theorem~A reflects a phenomenon specific to achiral Lefschetz fibrations. 
To the best of our knowledge, no analogous genus-rising operation is known in the chiral category.
For instance, for every positive integer $d$, the manifold
$\CP\sharp(12d+5)\CPb$ admits both genus-$3d$ and genus-$4d$ chiral Lefschetz fibrations (see \cite{Ito, AM0}). 
Moreover, for every odd integer $d\geq 3$, the manifold $\CP\sharp d^2\CPb$ admits chiral Lefschetz fibrations of genera $(d-1)(d-2)/2$
and $(d^2-5)/4$ (see \cite{GS}).  
However, these examples do not arise from any known genus-rising procedure.

Throughout this paper, we have focused on achiral and nonorientable Lefschetz fibrations admitting sections. 
However, examples without sections are also known. Perhaps the most classical example is the genus-$1$ achiral Lefschetz fibration on $\mathbb{S}^4$ constructed by Matsumoto \cite{Ma2}. 
Another example is the genus-$(d-1)(2d-1)$ achiral Lefschetz fibration on $\mathbb{CP}^2 \sharp \overline{\mathbb{CP}}\,^2 \sharp (d^2-1)(\mathbb{S}^3\times\mathbb{S}^1)$ $(d\geq 2)$ constructed by Gompf \cite{Gompf}. 
In the nonorientable category, there exist genus-$2$ nonorientable Lefschetz fibrations without sections (see \cite{MO}). 
We also note that, for a long time, it was unknown whether every chiral Lefschetz fibration admits a section. 
Recently, Baykur and Hamada \cite{BH} constructed chiral Lefschetz fibrations without sections.

Theorem~C is currently restricted to the achiral setting. 
The proof relies on the Johnson homomorphism for orientable surfaces, and our argument does not directly extend to mapping class groups of closed nonorientable surfaces. 
It would be interesting to investigate whether the mod-$2$ Johnson homomorphism introduced by Hirose and Sato \cite{HS} can be used to establish a nonorientable analogue of Theorem~C.

Our genus-rising operation for nonorientable Lefschetz fibrations is realized by taking a section sum with an achiral Lefschetz fibration on $\mathbb{S}^2\times \mathbb{S}^2$. 
It is natural to ask whether such an operation can be realized entirely within the nonorientable category. 
More precisely, it is unknown whether a genus-rising operation for nonorientable Lefschetz fibrations can be realized by section sums in which both summands are nonorientable.

It was shown in \cite{LP,AO,AA,T} that every compact Stein surface admits a positive allowable Lefschetz fibration. 
Akbulut and Ozbagci \cite{AO} further showed that every compact Stein surface admits infinitely many pairwise inequivalent positive allowable Lefschetz fibrations over $\mathbb{D}^2$, with arbitrarily large fiber genera. 
By contrast, Theorem~C yields infinitely many pairwise nonisomorphic achiral Lefschetz fibrations with the same fiber genus on a fixed closed $4$-manifold. 

\section*{Acknowledgments} The first author was supported by JSPS KAKENHI Grant Number 25K07003. 
The second author was supported by the JST OU-SPRING, and the Public Interest Incorporated Foundation "Ohmoto ikueikai" in carrying out this research. 
The authors would like to thank Susumu Hirose for discussions on the proof of Lemmas~\ref{lemma:3} and~\ref{lemma:4}, Masatoshi Sato for taking the time to listen to our thoughts on Section~\ref{proofprop:1}, and Kouichi Yasui for sharing his comments on the results and his helpful suggestions on the manuscript, which improved its clarity and presentation. 

\section*{Declaration of AI Use}
The authors used Microsoft Copilot, Gemini, and Claude to assist with English proofreading, stylistic improvements, and validity checks.
In particular, AI assistance helped identify missing cases in the proof of Corollary~\ref{cor:1} and suggested proofs for those cases, which the authors subsequently checked and refined. 
Except for these suggested proofs, all mathematical results and proofs were developed by the authors, and all proofs were independently verified by them.


\begin{thebibliography}{99}
\bibitem{AA} S. Akbulut and M. F. Arikan, \emph{A note on Lefschetz fibrations on compact Stein 4-manifolds}, Commun. Contemp. Math. \textbf{14} (2012), no. 5, 1250035, 14pp. 

\bibitem{AO} S. Akbulut and B. Ozbagci, \emph{Lefschetz fibrations on compact Stein surfaces}, Geometry and Topology \textbf{5} (2001) 319--334. 

\bibitem{AM0} A. Akhmedov and N. Monden, \emph{Constructing Lefschetz fibrations via daisy substitutions}, Kyoto J. Math., \textbf{56} (2016), 501--529. 

\bibitem{AM} A. Akhmedov, N. Monden, \emph{Geography of symplectic $4$-manifolds admitting Lefschetz fibrations and their indecomposability}, 
J. Math. Soc. Japan \textbf{76} (2024), no.  2, 337--391. 

\bibitem{Altunoz} T. Altun\"{o}z, \emph{The number of singular fibers in hyperelliptic Lefschetz fibrations}, J. Math. Soc. Japan, \textbf{72} (2020), 1309--1325. 

\bibitem{Baykur1} R. I. Baykur, \emph{Inequivalent Lefschetz fibrations and surgery equivalence of symplectic $4$-manifolds}, J. Symplectic Geom. {\bf 14} (2016), no.  3, 671--686.

\bibitem{Baykur2} R. I. Baykur, \emph{Inequivalent Lefschetz fibrations on rational and ruled surfaces}, Proc. Sympos. Pure Math. {\bf 102}, 21--28 (2019). 

\bibitem{Baykur3} R. I. Baykur, \emph{Small exotic $4$-manifolds and symplectic Calabi–Yau surfaces via genus-3 pencils}, pp. 185--221 in Gauge theory and low-dimensional topology—progress and interaction, edited by J. A. Baldwin et al., Open Book Ser. \textbf{5}, Math. Sci. Publ., Berkeley, CA, 2022. 

\bibitem{BH} R. I. Baykur and N. Hamada, \emph{Sections, pseudosections, and multisections of Lefschetz fibrations}, arXiv:2610.01776. 

\bibitem{BaykurHayano} R. I. Baykur and K. Hayano, \emph{Multisections of Lefschetz fibrations and topology of symplectic $4$-manifolds}, Geom. Topol. {\bf 20} (2016), no.  4, 2335--2395. 

\bibitem{BaykurHayanoMonden} R. I. Baykur, K. Hayano and N. Monden, \emph{Unchaining surgery and topology of symplectic $4$-manifolds}, Math. Z. \textbf{303} (2023), no.  3, Paper no.  77, 32 pp. 

\bibitem{BKM} R. I. Baykur, M. Korkmaz, and N. Monden, \emph{Sections of surface bundles and Lefschetz fibrations}, Trans. Amer. Math. Soc. \textbf{365} (2013), no.  11, 5999--6016.

\bibitem{CZ} S. M. Camponovo and D. Zuddas, \emph{On the existence of Lefschetz open book decompositions of $4$-manifolds}, arXiv:2612.01366. 

\bibitem{De} M.Dehn, \emph{DieGruppeder Abbildungsklassen}, Acta Math. \textbf{69} (1938), 135--206. 

\bibitem{Do} S. Donaldson, \emph{Lefschetz pencils on symplectic manifolds}, J. Differential Geom., \textbf{53} (1999), 205--236.

\bibitem{EMV} H. Endo, T. E. Mark, and J. Van Horn-Morris, \emph{Monodromy substitutions and rational blowdowns}, J. Topol. \textbf{4} (2011), 227--253.

\bibitem{EF} J. B. Etnyre and T. Fuller, \emph{Realizing $4$-manifolds as achiral Lefschetz fibrations}, Int. Math. Res. Not. 2006, Art. ID 70272, 21 pp. 


\bibitem{FM} B. Farb and D. Margalit, \emph{A Primer on Mapping Class Groups}, Princeton Mathematical Series, pp. 623--658. Princeton University Press, Princeton (2012). 


\bibitem{Gompf} R. E. Gompf, \emph{On sections of maps from $4$-manifolds to the $2$-sphere}, arXiv:2506.18066. 

\bibitem{GS} R. E. Gompf and A. I. Stipsicz, \emph{$4$-manifolds and Kirby Calculus}, Graduate Studies in Mathematics, vol. 20, Amer. Math. Soc., Providence, RI, 1999. 


\bibitem{Harer} J. L. Harer, \emph{Pencils of curves on $4$-manifold}, Ph.D. thesis, University of California, Berkeley, 1979.

\bibitem{HS} S. Hirose and M. Sato, \emph{A minimal generating set of the level 2 mapping class group of a non-orientable surface}, Math. Proc. Cambridge Philos. Soc. \textbf{157} (2014), no.  2, 345--355. 

\bibitem{Ito} T. Ito, \emph{Splitting of singular fibers in certain holomorphic fibrations}, J. Math. Sci. Univ. Tokyo \textbf{9} (2002), 425--480. 

\bibitem{Jo} D. Johnson, \emph{Homeomorphisms of a surface which act trivially on homology}, Proc. Amer. Math. Soc. \textbf{75} (1979), 119--125.

\bibitem{Joh80} D. Johnson, \emph{An abelian quotient of the mapping class group $\mathcal{I}_g$}, Math. Ann., \textbf{249}(3) (1980), 225--242. 

\bibitem{Kas} A. Kas, \emph{On the handlebody decomposition associated to a Lefschetz fibration}, Pacific J. Math. \textbf{89} (1980), 89--104.






\bibitem{LS} S. E. B. Lee and C. A. Serv{\'a}n, \emph{Infinitely many Lefschetz pencils on ruled surfaces}, arXiv:2602.10051. 
 
\bibitem{Li} T.-J. Li, \emph{Symplectic Parshin–Arakelov inequality}, Int. Math. Res. Not., (2000), no. 18, 941--954.

\bibitem{LP} A. Loi and R. Piergallini, \emph{Compact Stein surfaces with boundary as branched covers of $B^4$}, Invent. Math. \textbf{143} (2001), no. 2 325--348. 

\bibitem{Ma2} Y. Matsumoto, \emph{On $4$-manifolds fibered by tori}, Proc. Japan Acad. \textbf{58} (1982), 298--301.

\bibitem{Matsumoto} Y. Matsumoto, \emph{Lefschetz fibrations of genus two --- a topological approach}, Topology and Teichm$\ddot{\textnormal{u}}$ller spaces (Katinkulta, 1995), 123--148, World Sci. Publ., River Edge, NJ, 1996.

\bibitem{MO} M. Miller and B. Ozbagci, \emph{Lefschetz fibrations on nonorientable $4$-manifolds}, Pacific J. Math. \textbf{312} (2021), no.  1, 177--202. 

\bibitem{ParkYun1} J. Park and K.-H. Yun, \emph{Nonisomorphic Lefschetz fibrations on knot surgery $4$-manifolds}, Math. Ann. {\bf 345} (2009), no.  3, 581--597.

\bibitem{ParkYun2} J. Park and K.-H. Yun, \emph{Lefschetz fibration structures on knot surgery $4$-manifolds}, Michigan Math. J. {\bf 60} (2011), no.  3, 525--544.

\bibitem{ParkYun3} J. Park and K.-H. Yun, \emph{Lefschetz fibrations on knot surgery $4$-manifolds via Stallings twist}, Michigan Math. J. {\bf 66} (2017), no.  3, 481--498. 

\bibitem{PV} O. Plamenevskaya and J. Van Horn-Morris, \emph{Planar open books, monodromy factorizations and symplectic fillings}, Geom. Topol. \textbf{14} (2010), 2077--2101.

\bibitem{Smith1} I. Smith, \emph{Symplectic geometry of Lefschetz fibrations}, Ph.D. thesis, University of Oxford (1998). 

\bibitem{Smith2} I. Smith, \emph{Geometric monodromy and the hyperbolic disc}, Q. J. Math. \textbf{52} (2001), 217--228. 

\bibitem{St} A. Stipsicz, \emph{Indecomposability of certain Lefschetz fibrations}, Proc. Amer. Math. Soc. \textbf{129} (2001), no.  5, 1499--1502.

\bibitem{St2}  A. Stipsicz, \emph{Singular fibers in Lefschetz fibrations on manifolds with $b^+_2 = 1$}, Topology Appl., \textbf{117}
(2002), 9--21. 

\bibitem{Stukow} M. Stukow, \emph{Commensurability of geometric subgroups of mapping class groups}, Geom. Dedicata \textbf{143} (2009), 117--142.

\bibitem{T} A. Tanaka, \emph{A Simple Construction of Lefschetz Fibrations on Compact Stein Surfaces}, arXiv:2512.06302. 

\bibitem{Yoshikawa} T. Yoshikawa, \emph{Orientation double covers of non-orientable Lefschetz fibrations}, Geom. Dedicata \textbf{220} (2026), no.  4, Paper no.  46, 17 pp. 


\end{thebibliography}
\end{document}